\documentclass[11pt]{article}
\usepackage[margin=1in]{geometry}
\usepackage{graphicx} % Required for inserting images
\usepackage{multirow}%
\usepackage{amsmath,amssymb,amsfonts}%
\usepackage{amsthm}%
\usepackage{mathrsfs}%
\usepackage[title]{appendix}%
\usepackage{xcolor}%
\usepackage{textcomp}%
\usepackage{manyfoot}%
\usepackage{booktabs}%
\usepackage{algorithm}%
\usepackage{algorithmicx}%
\usepackage{algpseudocode}%
\usepackage{listings}%
\usepackage{subcaption}
\usepackage{caption}
\usepackage{rotating}
\usepackage{comment}
\usepackage{soul}
\usepackage[english]{babel}
\usepackage[colorlinks,linkcolor=blue,anchorcolor=blue,citecolor=blue]{hyperref}
\usepackage{mwe}
\usepackage[shortlabels]{enumitem}

\graphicspath{{Fig/}}

\theoremstyle{thmstyletwo}%
\newtheorem{theorem}{Theorem}%  meant for continuous numbers
\newtheorem{example}{Example}%
\newtheorem{remark}{Remark}%
\newtheorem{lemma}{Lemma}

\numberwithin{equation}{section}

\newcommand{\mat}[1]{\begin{bmatrix}#1 \\ \end{bmatrix}}

\newcommand{\cblue}[1]{{\color{blue}  #1}}

\newcommand\keywords{\textbf{Keywords. }}

\title{A Diagonalization-Based Preconditioner for Crank–Nicolson Discretized Parabolic Optimal Control Problems}
\author{Po Yin Fung\thanks{Department of Mathematics, Simon Fraser University, Burnaby, BC, V5A 1S6, Canada (\cblue{pyf3@sfu.ca}).} \and Sean Y. Hon\thanks{Corresponding Author. Department of Mathematics, Hong Kong Baptist University, Hong Kong SAR (\cblue{seanyshon@hkbu.edu.hk}).} }
\date{}

\begin{document}

\maketitle

\abstract{
We propose a diagonalization-based preconditioner for all-at-once systems arising from distributed parabolic optimal control problems discretized in time by the Crank--Nicolson method. The construction replaces the two temporal Toeplitz matrices associated with the difference and averaging operators with simultaneously diagonalizable $\epsilon$-circulant matrices within a rotated block-diagonal framework. Consequently, after fast Fourier transforms in time, each application of the preconditioner reduces to independent complex-shifted spatial solves. We prove that, when $\epsilon=\mathcal{O}(\sqrt{\tau})$, where $\tau$ denotes the temporal step size, the right-preconditioned GMRES method converges at a rate independent of the spatial and temporal discretization sizes and of the regularization parameter. Numerical experiments with finite-difference discretizations illustrate these mesh-independent iteration counts.
}


\section{Introduction}
We consider a distributed optimal control problem governed by a parabolic partial differential equation. Specifically, we seek to minimize the quadratic cost functional:
\begin{equation}\label{eqn:Cost_functional_heat}
\min_{y,u}~ \mathcal{J}(y,u):=\frac{1}{2}\| y - g \|^{2}_{L^2(\Omega \times (0,T))} + \frac{\gamma}{2}\| u \|^{2}_{L^2(\Omega \times (0,T))},
\end{equation}
subject to the state equation
\begin{equation}\label{eqn:heat}
\left\{
\begin{array}{lc}
 y_{t} - \mathcal{L} y = f + u, \quad (x,t)\in \Omega \times (0,T], \qquad  y = 0, \quad (x,t)\in \partial \Omega \times (0,T], \\
y(x,0)=y_0, \quad x \in \Omega,
\end{array}
	\right.\,
\end{equation}
where $u$ is the distributed control, $g$ is the desired state, and
$\gamma>0$ is a regularization parameter. Moreover, $\mathcal{L}=\nabla\cdot\bigl(a(x)\nabla\bigr)$, while $f$ and $y_0$ are prescribed problem-dependent functions. Under standard assumptions on the domain, the coefficient $a$, and the problem data, fundamental properties such as the existence, uniqueness, and regularity of the optimal solution are well established; see, for example, \cite{lions_1971}. 

By exploiting the strict convexity of the objective functional and the linearity of the state equation, the optimal solution of (\ref{eqn:Cost_functional_heat}) \& (\ref{eqn:heat}) can be characterized by the following optimality system:
\begin{equation}\label{eqn:heat_2}
\left\{
\begin{array}{lc}
 y_{t} - \mathcal{L} y - \frac{1}{\gamma} p= f,\quad (x,t)\in \Omega \times (0,T], \qquad y = 0,\quad  (x,t)\in \partial \Omega \times (0,T], \\
y(x,0)=y_0, \quad  x \in \Omega,\\
-p_{t} - \mathcal{L} p + y = g, \quad (x,t)\in \Omega \times (0,T], \qquad p = 0, \quad (x,t) \in \partial \Omega \times (0,T], \\
p(x,T) = 0, \quad  x \in \Omega,
\end{array}
	\right.
\end{equation}
Here, \(p\) denotes the adjoint variable, and the control variable has
been eliminated using the first-order optimality condition.

Optimization problems constrained by parabolic equations have received considerable attention over the past several decades. We refer to
\cite{lions_1971,Hinze_2008,Troltzsch2010,Borzi_2011} and the references therein for comprehensive treatments of their analytical and numerical aspects.

Following \cite{LinWu2024,WuZhou2020,WuWangZhou2023,LevequePearson22}, we discretize \eqref{eqn:heat_2} in time using the second-order accurate Crank--Nicolson method and in space using a standard finite difference or finite element discretization. Let $\tau=T/n$ denote the temporal step size. The resulting discrete equations, for $k=0,\ldots,n-1$, are
\begin{eqnarray*}
M_{m}\frac{\mathbf{y}_m^{(k+1)} - \mathbf{y}_m^{(k)} }{\tau} +  \frac{1}{2}K_m  (\mathbf{y}_m^{(k+1)} + \mathbf{y}_m^{(k)})  &=&  \frac{1}{2} M_{m}(\mathbf{f}_m^{(k+1)} + \mathbf{f}_m^{(k)} + \frac{1}{\gamma} (\mathbf{p}_m^{(k)} + \mathbf{p}_m^{(k+1)}) ), \\
-M_{m}\frac{\mathbf{p}_m^{(k+1)} - \mathbf{p}_m^{(k)} }{\tau} + \frac{1}{2} K_m (\mathbf{p}_m^{(k)} + \mathbf{p}_m^{(k+1)})    &=&  \frac{1}{2} M_{m}(\mathbf{g}_m^{(k)} + \mathbf{g}_m^{(k+1)} - \mathbf{y}_m^{(k+1)} - \mathbf{y}_m^{(k)} ).
\end{eqnarray*} 

After incorporating the prescribed initial and terminal conditions, the fully discrete optimality system can be written in the all-at-once form
\begin{equation}\label{eqn:main_system_before}
\widetilde{\mathcal{A}} \begin{bmatrix} \mathbf{y}\\ \mathbf{p} \end{bmatrix} = \begin{bmatrix} \mathbf{g}\\  \mathbf{f} \end{bmatrix},
\end{equation}
where $\mathbf{y} = [ \mathbf{y}_m^{(1)}, \cdots, \mathbf{y}_m^{(n)}]^{\top}$, $\mathbf{p} = [ \mathbf{p}_m^{(0)},\cdots, \mathbf{p}_m^{(n-1)}]^{\top}$, 
\begin{eqnarray*}
    \mathbf{f}=\mat{\frac{\tau}{2} M_m (\mathbf{f}_m^{(1)} + \mathbf{f}_m^{(0)})+(M_{m} - \frac{1}{2}\tau K_m)\mathbf{y}_m^{(0)}\\
    \frac{\tau}{2} M_m (\mathbf{f}_m^{(2)} + \mathbf{f}_m^{(1)})\\
    \vdots\\
    \frac{\tau}{2} M_m (\mathbf{f}_m^{(n)} + \mathbf{f}_m^{(n-1)})},
\end{eqnarray*}
\begin{eqnarray*}
    \mathbf{g} = \frac{\tau}{2}\mat{ M_m (\mathbf{g}_m^{(0)} + \mathbf{g}_m^{(1)} - \mathbf{y}_m^{(0)})\\
    M_m (\mathbf{g}_m^{(1)} + \mathbf{g}_m^{(2)})\\
    \vdots\\
    M_m (\mathbf{g}_m^{(n-1)} + \mathbf{g}_m^{(n)})},
\end{eqnarray*}

\begin{eqnarray}\label{eqn:matrix_A_before}
\widetilde{\mathcal{A}} &=&
 \begin{bmatrix} 
\tau B_n^{(2)} \otimes M_{m}  &   (B_n^{(1)})^{\top} \otimes M_{m} + \tau  (B_n^{(2)})^{\top} \otimes K_m \\
 B_n^{(1)} \otimes M_{m} + \tau  B_n^{(2)} \otimes K_m  &  -\frac{\tau}{\gamma} (B_n^{(2)})^{\top} \otimes M_{m}
\end{bmatrix},
\end{eqnarray}
and the bidiagonal Toeplitz matrices $B_n^{(1)}, B_n^{(2)}$ are, respectively,
\begin{equation*}
B_n^{(1)} = \begin{bmatrix}
1 &   &  &  & \\
-1  & 1    & & & \\
   &  -1  & 1  & &  \\
  &     & \ddots & \ddots &  \\
 &  &    & -1 & 1
\end{bmatrix}, \quad
B_n^{(2)} = \frac{1}{2}\mat{
1& & & & \\
1&1& & & \\
 &1&1& & \\
 & &\ddots&\ddots& \\
 & & &1&1}.
\end{equation*}

Here, $M_m$ and $K_m$ denote the mass and stiffness matrices, respectively. For a finite-difference discretization, one has $M_m=I_m$ and $K_m=-L_m$, where $-L_m$ is the discretization matrix of the negative Laplacian. Throughout this work, we assume that $M_m$ and $K_m$ satisfy the following standard conditions; see, for example, \cite[Section~2]{doi:10.1137/20M1316354}.
\begin{enumerate}
	\item The matrices $M_{m}$ and $K_{m}$ are (real) symmetric positive definite;
	\item The matrices $M_{m}$ and $K_{m}$ are sparse, having only $\mathcal{O}(m)$ nonzero entries;
    \item The matrix $M_{m}$ has a spectral condition number uniformly upper bounded with respect to $m$, i.e., there exists a positive finite constant $c_0$, independent of $m$, such that 
        \begin{equation}\label{eqn:constant_c0}
        \sup\limits_{m>0}\kappa_2(M_{m})\leq c_0<+\infty,
        \end{equation}
        where $\kappa_2(M_{m}):=||M_{m}||_2||M_m^{-1}||_2$ denotes the spectral condition number of $M_m$.
\end{enumerate}
These assumptions are satisfied, for example, by standard finite element discretizations of the spatial operator $\mathcal{L}$ under suitable regularity and mesh conditions.

For the subsequent analysis, we transform \eqref{eqn:main_system_before} into the equivalent system
\begin{equation}\label{eqn:main_system}
{\mathcal{A}}\begin{bmatrix} \sqrt{\gamma}\mathbf{y}\\ \mathbf{p} \end{bmatrix} = \begin{bmatrix} \mathbf{g}\\ -\sqrt{\gamma} \mathbf{f} \end{bmatrix},
\end{equation}
where 
\begin{eqnarray}\label{eqn:matrix_A}
{\mathcal{A}} &=&\nonumber
 \begin{bmatrix} 
\alpha B_n^{(2)} \otimes M_{m}  &   (B_n^{(1)})^{\top} \otimes M_{m} + \tau  (B_n^{(2)})^{\top} \otimes K_m \\
 -(B_n^{(1)} \otimes M_{m} + \tau  B_n^{(2)} \otimes K_m)  &  \alpha (B_n^{(2)})^{\top} \otimes M_{m}
\end{bmatrix}\\
&=&
\begin{bmatrix} 
\alpha B_n^{(2)}\otimes M_m
&
\mathcal{T}^\top
\\
-\mathcal{T}
&
\alpha(B_n^{(2)})^\top\otimes M_m
\end{bmatrix},
\end{eqnarray}
with $\alpha = \frac{\tau}{\sqrt{\gamma}}$ and
\begin{equation}\label{eqn:matrix_T}
\mathcal{T}=B_n^{(1)} \otimes M_{m} + \tau  B_n^{(2)} \otimes K_m.
\end{equation}

It is also useful to introduce the lower triangular Toeplitz matrix
\begin{equation}\label{eqn:matrix_B_n}
B_n = \begin{bmatrix}
2 &   &  &  & \\
-4  & 2   & & & \\
4  & -4   & 2  & &  \\
\vdots  & \ddots    & \ddots & \ddots &  \\
4\cdot(-1)^{n-1} & \cdots & 4    & -4  & 2 
\end{bmatrix}.
\end{equation}
Incidentally, $B_n$ can be expressed as the product of two Toeplitz matrices, i.e., $B_n=B_n^{(1)}(B_n^{(2)})^{-1}=(B_n^{(2)})^{-1}B_n^{(1)}$.

A variety of efficient preconditioned iterative methods have been developed for solving systems of the form \eqref{eqn:main_system_before}. One widely studied class consists of diagonalization-based circulant preconditioners
\cite{WuZhou2020,Bouillon2024,FungHon_2024}. The principal idea is to approximate the temporal Toeplitz matrices $B_n^{(1)}$ and $B_n^{(2)}$ in \eqref{eqn:matrix_T} by suitable circulant or skew-circulant matrices. The resulting preconditioners can then be inverted efficiently through fast Fourier transforms (FFTs), making them particularly attractive for parallel-in-time implementations. Related ideas have also been applied to optimal control problems governed by wave equations; see \cite{liuWu_optimal,hondongSC2023}. Although these methods often exhibit promising numerical performance, the corresponding convergence theory is generally not robust with respect to all problem parameters. A principal difficulty is the low-rank yet non-negligible perturbation introduced when the temporal Toeplitz matrices are replaced by circulant approximations.

Another important class of methods is based on matching Schur complement (MSC) preconditioners
\cite{WuWangZhou2023,LevequePearson22,LinWu2024}. These methods belong to the broader framework of block preconditioning techniques for saddle point systems; see, for example,
\cite{pearson2012regularization,ANU:9672992}. Their effectiveness depends on constructing suitable and computationally tractable approximations to the associated Schur complements
\cite{PearsonWathen2012,LevequePearson22}, together with classical block preconditioning strategies
\cite{AxelssonNeytcheva2006,MurphyGolubWathen2000}. In several recent studies
\cite{WuWangZhou2023,LinWu2024}, MSC preconditioners have been combined with $\epsilon$-circulant techniques, which have attracted considerable interest in the efficient solution of evolutionary PDEs; see, for example,
\cite{doi:10.1137/20M1316354,doi:10.1137/19M1309869,LiLinHon2024,Linhonwave2025,WuWangZhou2023,2024arXiv240116113Z,2020arXiv200509158G}.
Under suitable assumptions, these methods yield GMRES \cite{Saad_Schultz_1986} convergence rates that are independent of the spatial and temporal discretization sizes. However, because their construction is not based on a complete block diagonalization in the temporal direction, their potential for highly parallel implementation may be more limited than that of fully diagonalization-based parallel-in-time methods.

To combine the algorithmic advantages of temporal diagonalization with the flexibility of $\epsilon$-circulant approximation, a rotated block-diagonal $\epsilon$-circulant preconditioner was recently proposed in \cite{Hon2026} for a parabolic optimal control problem discretized in time by the backward Euler method. The resulting strategy differs fundamentally from MSC preconditioning: rather than approximating a Schur complement, it constructs an efficiently diagonalizable approximation directly from a rotated block representation \cite{bailu2021} of the all-at-once optimality system. An important feature of that method is that mesh-independent convergence can be established when
$\epsilon=\mathcal{O}(\sqrt{\tau})$.

In this work, we extend the rotated block-diagonal $\epsilon$-circulant approach from the first-order backward Euler discretization to the second-order Crank--Nicolson method. This extension is not obtained by simply replacing one time-stepping method with another. For backward Euler, the temporal coupling is described by a single bidiagonal Toeplitz matrix, $B_n^{(1)}$. In contrast, Crank--Nicolson introduces both the difference matrix $B_n^{(1)}$ and the averaging matrix $B_n^{(2)}$. Moreover, these matrices and their transposes occur in different blocks of the state--adjoint linear system. Consequently, the preconditioner must handle both temporal matrices simultaneously, and the analysis developed for backward Euler cannot be applied directly. New arguments are therefore required to bound the errors arising from the separate $\epsilon$-circulant approximations of $B_n^{(1)}$ and $B_n^{(2)}$. We prove that, when $\epsilon=\mathcal{O}(\sqrt{\tau})$, the convergence rate of preconditioned GMRES is independent of both the spatial and temporal discretization sizes, $m$ and $n$. This result establishes the robustness of the proposed preconditioner with respect to spatial and temporal mesh refinement while retaining the computational advantages of temporal diagonalization.

More specifically, we develop and analyze a diagonalization-based preconditioned GMRES method for the nonsymmetric system \eqref{eqn:main_system}. We begin with the following rotated block-diagonal (RBD) preconditioner first developed in \cite{bailu2021}:
\begin{eqnarray}\label{eqn:matrix_P}
\mathcal{P} = \frac{1}{2}
\begin{bmatrix} 
 I_{mn}  &  I_{mn} \\
 -I_{mn}  &  I_{mn} 
\end{bmatrix}
\begin{bmatrix} 
 \mathcal{T} + \alpha B_n^{(2)} \otimes M_m  & \\
   & \mathcal{T}^{\top} + \alpha(B_n^{(2)})^\top\otimes M_m
\end{bmatrix},
\end{eqnarray}
where $\mathcal{T}$ is defined in \eqref{eqn:matrix_T}. As established later in Theorem~\ref{thm:spectum_of_H_inv_B}, $\mathcal{P}$ provides an effective preconditioner for $\mathcal{A}$. However, applying $\mathcal{P}^{-1}$ directly is generally computationally expensive because the temporal Toeplitz blocks cannot be diagonalized by the discrete Fourier transform.

To obtain an efficiently implementable alternative, we propose the following ParaDiag preconditioner:
\begin{eqnarray}\label{eqn:matrix_P_eps}
\mathcal{P}_{\epsilon} = \frac{1}{2}
\begin{bmatrix} 
 I_{mn}  &  I_{mn} \\
 -I_{mn}  &  I_{mn} 
\end{bmatrix}
\begin{bmatrix} 
 \mathcal{C}_{\epsilon}+ \alpha C_{\epsilon,n}^{(2)} \otimes M_m  & \\
   & \mathcal{C}_{\epsilon}^{\top} + \alpha (C_{\epsilon,n}^{(2)})^{\top} \otimes M_m 
\end{bmatrix},
\end{eqnarray}
which we refer to as the RBD $\epsilon$-circulant preconditioner. Here, 
\begin{eqnarray*}\label{eqn:matrix_C_eps}
    \mathcal{C}_{\epsilon} = C_{\epsilon,n}^{(1)} \otimes M_m + \tau  C_{\epsilon,n}^{(2)} \otimes K_{m},
\end{eqnarray*}
where
$C_{\epsilon,n}^{(1)}$ and $C_{\epsilon,n}^{(2)}$ are defined as 
\begin{eqnarray}\label{eqn:matrix_C_eps_n}
    C_{\epsilon,n}^{(1)}=\begin{bmatrix}
1 &   &  &  & -\epsilon\\
-1  & 1    & & & \\
   &  -1  & 1  & &  \\
  &     & \ddots & \ddots &  \\
 &  &    & -1 & 1
\end{bmatrix}, \quad
C_{\epsilon,n}^{(2)} = \frac{1}{2}\begin{bmatrix}
1 &   &  &  & \epsilon\\
1  & 1    & & & \\
   &  1  & 1  & &  \\
  &     & \ddots & \ddots &  \\
 &  &    & 1 & 1
\end{bmatrix},
\end{eqnarray}
and $\epsilon \in (0,1]$. 

The matrices $C_{\epsilon,n}^{(1)}$ and $C_{\epsilon,n}^{(2)}$ are
$\epsilon$-circulant and therefore admit the eigendecompositions
\cite{Bertaccini_Ng_2003,BiniLatoucheMeini}
\begin{equation*}\label{eqn:decomposition_eps}
    C_{\epsilon,n}^{(j)} = D_{\epsilon}^{-1} \mathbb{F}_{n} \Lambda_{\epsilon,n}^{(j)} \mathbb{F}_{n}^{*} D_{\epsilon},
\end{equation*}
where \[D_{\epsilon}=\operatorname{diag} \left(\epsilon^{\frac{i-1}{n}}\right)_{i=1}^{n},\] \[\mathbb{F}_n=\frac{1}{\sqrt{n}}[\theta_n^{(i-1)(j-1)}]_{i,j=1}^{n} \quad \textrm{with} \quad  \theta_n =\exp\left(\frac{2\pi {\bf i}}{n}\right),\] and $\Lambda_{\epsilon,n}^{(j)}= \operatorname{diag}(\lambda_{\epsilon,i-1}^{(j)})_{i=1}^{n}$ with  \[ \lambda_{\epsilon,k}^{(1)}=1-\epsilon^{\frac{1}{n}} \theta_{n}^{-k},\quad \textrm{and} \quad \lambda_{\epsilon,k}^{(2)}=\frac{1}{2}+\frac{1}{2}\epsilon^{\frac{1}{n}} \theta_{n}^{-k}.\] 
Here, $\mathbf{i}=\sqrt{-1}$ denotes the imaginary unit. The simultaneous diagonalizability of
$C_{\epsilon,n}^{(1)}$ and $C_{\epsilon,n}^{(2)}$ enables the action of
$\mathcal{P}_{\epsilon}^{-1}$ to be decomposed into independent spatial subproblems, which can be solved concurrently across the temporal frequencies.

The main contribution of this work is therefore not merely the use of Crank--Nicolson time stepping, but the construction and rigorous analysis of an RBD $\epsilon$-circulant preconditioner that respects the two-matrix temporal structure induced by this second-order discretization. In particular, rather than approximating the dense matrix
$B_n=B_n^{(1)}(B_n^{(2)})^{-1}$ directly as done in \cite{LinWu2024}, we approximate the sparse bidiagonal matrices $B_n^{(1)}$ and $B_n^{(2)}$ separately. This construction preserves efficient temporal diagonalization while requiring a different convergence analysis from that used in the backward Euler case.

The remainder of the paper is organized as follows. In Section~\ref{sec:main}, we present the proposed preconditioners and establish the corresponding spectral and convergence results. Section~\ref{sec:numerical} reports numerical experiments demonstrating the effectiveness and robustness of the proposed method. Finally, concluding remarks are given in Section~\ref{sec:conclusion}.

\section{Main Result}\label{sec:main}
Before presenting our main result, we introduce some notation below.

Let \[\mathcal{G} = \frac{1}{2}\begin{bmatrix} 
 I_{mn}  &  I_{mn} \\
 -I_{mn}  &  I_{mn} 
\end{bmatrix},\qquad \mathcal{H}_{\epsilon}=\begin{bmatrix} 
 \mathcal{C}_{\epsilon} + \alpha C_{\epsilon,n}^{(2)} \otimes M_m  & \\
   & \mathcal{C}_{\epsilon}^{\top} + \alpha (C_{\epsilon,n}^{(2)})^{\top} \otimes M_m 
\end{bmatrix},\] and \[
\mathcal{B}=\begin{bmatrix} 
 \mathcal{T} + \alpha B_n^{(2)} \otimes M_m  & \mathcal{T}^{\top} - \alpha (B_n^{(2)})^{\top} \otimes M_m\\
 -\mathcal{T} + \alpha B_n^{(2)} \otimes M_m  & \mathcal{T}^{\top} + \alpha (B_n^{(2)})^{\top} \otimes M_m 
\end{bmatrix}.
\]
Then, it is straightforward to verify that
\begin{equation*}
    \mathcal{A}=\mathcal{G}\mathcal{B},\qquad \mathcal{P}_{\epsilon}=\mathcal{G}\mathcal{H}_{\epsilon}.
\end{equation*}

In this work, we propose the use of the matrix $\mathcal{P}_{\epsilon}$ to precondition the saddle point system described in \eqref{eqn:main_system}. In other words, we shall apply the GMRES solver to solve the following right-preconditioned system
\begin{equation}\label{eqn:preconditioned_system}
    \mathcal{A}\mathcal{P}_{\epsilon}^{-1}{\bf x}={\bf b},
\end{equation}
where
\begin{equation*}
    \mathbf{x} = \mathcal{P}_{\epsilon}\begin{bmatrix} \sqrt{\gamma}\mathbf{y}\\ \mathbf{p} \end{bmatrix} ,\qquad \mathbf{b}= \begin{bmatrix} \mathbf{g}\\ -\sqrt{\gamma} \mathbf{f} \end{bmatrix}.
\end{equation*}

We will focus on investigating the convergence rate of the GMRES solver for the preconditioned system mentioned above, by theoretically estimating a suitable choice of $\epsilon$.

Denote
\begin{equation*}
  \widetilde{\mathcal{H}}=\begin{bmatrix} 
  \widetilde{\mathcal{T}} + \alpha B_n^{(2)} \otimes {I}_{m} & \\
   & \widetilde{\mathcal{T}}^{\top} + \alpha (B_n^{(2)})^{\top} \otimes {I}_{m}
\end{bmatrix}.
\end{equation*}

Denote $\mathcal{S} = \operatorname{blkdiag}(B_n^{(2)} \otimes {I}_{m},(B_n^{(2)})^{\top} \otimes {I}_{m})$,
\begin{align*}
   & \mathcal{W} = \begin{bmatrix}
I_{n} \otimes M_{m}& \\
& I_{n} \otimes M_{m}
\end{bmatrix}, \qquad  \quad \widetilde{\mathcal{T}}=B_n^{(1)}\otimes I_m + \tau  B_n^{(2)}\otimes (M_{m}^{-\frac{1}{2}} K_{m} M_{m}^{-\frac{1}{2}}),\\
&\widetilde{\mathcal{B}}=\begin{bmatrix} 
 \widetilde{\mathcal{T}} + \alpha B_n^{(2)} \otimes {I}_{m}   & \widetilde{\mathcal{T}}^{\top} - \alpha (B_n^{(2)})^{\top} \otimes {I}_{m}\\
 -\widetilde{\mathcal{T}} + \alpha B_n^{(2)} \otimes {I}_{m}  &\widetilde{\mathcal{T}}^{\top} + \alpha (B_n^{(2)})^{\top} \otimes {I}_{m} 
\end{bmatrix},\qquad\widetilde{\mathcal{C}}_{\epsilon}=C_{\epsilon,n}^{(1)}\otimes I_m + \tau  C_{\epsilon,n}^{(2)}\otimes (M_{m}^{-\frac{1}{2}} K_{m} M_{m}^{-\frac{1}{2}}),\\
&\quad \widetilde{\mathcal{H}}_{\epsilon}=\begin{bmatrix} 
 \widetilde{\mathcal{C}}_{\epsilon} + \alpha C_{\epsilon,n}^{(2)} \otimes {I}_{m} & \\
   & \widetilde{\mathcal{C}}_{\epsilon}^{\top} + \alpha (C_{\epsilon,n}^{(2)})^{\top} \otimes {I}_{m} 
\end{bmatrix},\\%\qquad \widetilde{\mathcal{P}}_{\epsilon}=\mathcal{G}\widetilde{\mathcal{H}}_{\epsilon},\\
&\widehat{\mathcal{B}} = \begin{bmatrix}
    \widehat{\mathcal{T}} + \alpha I_{mn} & \widehat{\mathcal{T}}^{\top} - \alpha I_{mn}\\
    -\widehat{\mathcal{T}} + \alpha I_{mn} & \widehat{\mathcal{T}}^{\top} + \alpha I_{mn}
\end{bmatrix}, \quad
\widehat{\mathcal{H}} = \begin{bmatrix} 
    \widehat{\mathcal{T}} + \alpha I_{mn} & \\
    & \widehat{\mathcal{T}}^{\top} + \alpha {I}_{mn}
\end{bmatrix},
\end{align*}
where $\widehat{\mathcal{T}} = B_{n} \otimes I_{m} + \tau I_{n} \otimes (M_{m}^{-\frac{1}{2}} K_{m} M_{m}^{-\frac{1}{2}})$ and $B_{n}$ is defined in (\ref{eqn:matrix_B_n}). Note that
\begin{equation*}
    \widetilde{\mathcal{B}} = \widehat{\mathcal{B}}\mathcal{S}, \quad \widetilde{\mathcal{H}} = \widehat{\mathcal{H}}\mathcal{S}.
\end{equation*}
It is then easy to see that
\begin{equation*}
    \mathcal{T}={({I_{n} \otimes M_{m})}^{\frac{1}{2}}\widetilde{\mathcal{T}}({I_{n} \otimes M_{m})}^{\frac{1}{2}}}, \quad
    \mathcal{C}_{\epsilon}=({I_{n} \otimes M_{m})}^{\frac{1}{2}}\widetilde{\mathcal{C}}_{\epsilon}({I_{n} \otimes M_{m})}^{\frac{1}{2}},
\end{equation*}
and
\begin{equation*}
     \mathcal{B}=\mathcal{W}^{\frac{1}{2}}\widetilde{\mathcal{B}}\mathcal{W}^{\frac{1}{2}},\quad \mathcal{H}_{\epsilon}=\mathcal{W}^{\frac{1}{2}}\widetilde{\mathcal{H}}_{\epsilon}\mathcal{W}^{\frac{1}{2}}.
\end{equation*}
With the equations above, it is straightforward to verify that \eqref{eqn:preconditioned_system} can be rewritten as \[\mathcal{G}\mathcal{W}^{\frac{1}{2}}\widetilde{\mathcal{B}}\widetilde{\mathcal{H}}_{\epsilon}^{-1}\mathcal{W}^{-\frac{1}{2}}\mathcal{G}^{-1}{\bf x}={\bf b},\]  meaning that \eqref{eqn:preconditioned_system} can be converted into the following system
\begin{equation}\label{auxiliarysystem}
  \widetilde{\mathcal{B}}\widetilde{\mathcal{H}}_{\epsilon}^{-1}\tilde{\bf x}=  \tilde{\bf b},
\end{equation}
where  $\tilde{\bf b}=\mathcal{W}^{-\frac{1}{2}}\mathcal{G}^{-1}{\bf b}$; the unknown $\tilde{\bf x}$ in \eqref{auxiliarysystem} and the unknown  ${\bf x}$ in \eqref{eqn:preconditioned_system} are related by
\begin{equation*}
\tilde{\bf x}=    \mathcal{W}^{-\frac{1}{2}}\mathcal{G}^{-1}{\bf x}.
\end{equation*}

The convergence behavior of GMRES is closely related to the Krylov subspace. For a square matrix $\mathbf{E}\in \mathbb{R}^{k \times k}$ and a vector ${\bf y}\in \mathbb{R}^{k}$, a Krylov subspace of degree $j\geq 1$ is defined as follows
$$\mathcal{K}_j(\mathbf{E},{\bf y}):=\text{span}\{{\bf y},\mathbf{E}{\bf y},\mathbf{E}^2{\bf y},\dots,\mathbf{E}^{j-1}{\bf y} \}.$$
For a set $\mathcal{S}$ and a point $z$, we denote
$$z+\mathcal{S}:=\{z+y|y\in \mathcal{S}\}.$$
We recall the relation between the GMRES iterate and the Krylov subspace in the following lemma.
\begin{lemma}\label{lem:krylov}
	For a non-singular $k\times k$ real linear system ${\bf Z} {\bf y} = {\bf w}$, let ${\bf y}_j$ be the GMRES iterate at the $j$-th iteration $(j \geq 1)$ with ${\bf y}_0$ as an initial guess. Then, the $j$-th iterate ${\bf y}_j$ minimizes the residual error over the Krylov subspace $\mathcal{K}_j({\bf Z},{\bf r}_0)$ with ${\bf r}_0= {\bf w}-{\bf Z}{\bf y}_0,$ i.e.,	
	$$
	\mathbf{y}_{j}=\underset{\mathbf{c} \in \mathbf{y}_{0}+\mathcal{K}_{j}\left(\mathbf{Z}, \mathbf{r}_{0}\right)}{\arg \min }\|\mathbf{w}-\mathbf{Z} \mathbf{c}\|_{2}.
    $$
\end{lemma}

\begin{theorem}\label{gmrescvgrelationthm}
	Let $\tilde{\mathbf{x}}_{0}$ be arbitrary initial guess for \eqref{auxiliarysystem}. Let $\mathbf{x}_{0}:=\mathcal{G}\mathcal{W}^{\frac{1}{2}} \tilde{\mathbf{x}}_{0}$ be the initial guess for \eqref{eqn:preconditioned_system}. Let $\mathbf{x}_{j}(\tilde{\mathbf{x}}_{j}, \textnormal{respectively})$ be the j-th $(j \geq 1)$ iterate derived by applying GMRES solver to \eqref{eqn:preconditioned_system} $( \eqref{auxiliarysystem}, \textnormal{respectively})$ with $\mathbf{x}_{0}(\tilde{\mathbf{x}}_{0}, \textnormal{respectively})$ as an initial guess. Then,
	$$
	\left\|\mathbf{r}_{j}\right\|_{2} \leq \frac{1}{\sqrt{2}}||\mathcal{W}^{\frac{1}{2}}||_2||\tilde{\bf r}_j||_2,\quad j=1,2,...,
	$$
	where $\mathbf{r}_{j}:=\mathbf{b}-\mathcal{A}\mathcal{P}_{\epsilon}^{-1}  \mathbf{x}_{j}~(\tilde{\mathbf{r}}_{j}:=\tilde{\bf b} - \widetilde{\mathcal{B}}\widetilde{\mathcal{H}}_{\epsilon}^{-1} \tilde{\mathbf{x}}_{j}$, respectively$)$ denotes the residual vector at the $j$-th GMRES iteration for \eqref{eqn:preconditioned_system} $($\eqref{auxiliarysystem}, respectively$)$.
\end{theorem}
\begin{proof}
Note that
\begin{equation*}
   \mathcal{G}\mathcal{W}^{\frac{1}{2}}\tilde{\bf x}_j-{\bf x}_0= \mathcal{G}\mathcal{W}^{\frac{1}{2}}\tilde{\bf x}_j-\mathcal{G}\mathcal{W}^{\frac{1}{2}}\tilde{\bf x}_0=\mathcal{G}\mathcal{W}^{\frac{1}{2}}(\tilde{\bf x}_j-\tilde{\bf x}_0).
\end{equation*}
By definition of $\tilde{\bf x}_j$ and $\tilde{\bf x}_0$, we know that $\tilde{\bf x}_j-\tilde{\bf x}_0\in\mathcal{K}_j(\widetilde{\mathcal{B}}\widetilde{\mathcal{H}}_{\epsilon}^{-1},\tilde{\mathbf{r}}_{0})$ with $\tilde{\mathbf{r}}_{0}=\tilde{\bf b} - \widetilde{\mathcal{B}}\widetilde{\mathcal{H}}_{\epsilon}^{-1} \tilde{\mathbf{x}}_{0}$, meaning that there exists real scalars $\eta_0,\eta_1,...,\eta_{j-1}$ such that
\begin{align*}
 \tilde{\bf x}_j-\tilde{\bf x}_0&=   \sum\limits_{k=0}^{j-1}\eta_k(\widetilde{\mathcal{B}}\widetilde{\mathcal{H}}_{\epsilon}^{-1})^{k}\tilde{\mathbf{r}}_{0}\\
 &=   \sum\limits_{k=0}^{j-1}\eta_k\mathcal{W}^{-\frac{1}{2}}\mathcal{G}^{-1}(\mathcal{G}\mathcal{W}^{\frac{1}{2}}\widetilde{\mathcal{B}}\widetilde{\mathcal{H}}_{\epsilon}^{-1}\mathcal{W}^{-\frac{1}{2}}\mathcal{G}^{-1})^{k}\mathcal{G}\mathcal{W}^{\frac{1}{2}}\tilde{\mathbf{r}}_{0}\\
 &= \sum\limits_{k=0}^{j-1}\eta_k\mathcal{W}^{-\frac{1}{2}}\mathcal{G}^{-1}(\mathcal{A}\mathcal{P}_{\epsilon}^{-1} )^{k}\mathcal{G}\mathcal{W}^{\frac{1}{2}}\tilde{\mathbf{r}}_{0}\\
 &= \sum\limits_{k=0}^{j-1}\eta_k\mathcal{W}^{-\frac{1}{2}}\mathcal{G}^{-1}( \mathcal{A}\mathcal{P}_{\epsilon}^{-1})^{k}({\bf b}-\mathcal{A}\mathcal{P}_{\epsilon}^{-1}{\bf x}_0)= \mathcal{W}^{-\frac{1}{2}}\mathcal{G}^{-1}\sum\limits_{k=0}^{j-1}\eta_k(\mathcal{A}\mathcal{P}_{\epsilon}^{-1} )^{k}{\bf r}_0.
\end{align*}
Therefore, we have $\mathcal{G}\mathcal{W}^{\frac{1}{2}}(\tilde{\bf x}_j-\tilde{\bf x}_0)
\in\mathcal{K}_j(\mathcal{A}\mathcal{P}_{\epsilon}^{-1} ,{\bf r}_0)$. Hence, 
\begin{equation*}
     \mathcal{G}\mathcal{W}^{\frac{1}{2}}\tilde{\bf x}_j-{\bf x}_0\in \mathcal{K}_j(\mathcal{A} \mathcal{P}_{\epsilon}^{-1},{\bf r}_0).
\end{equation*}
In other words, $\mathcal{G}\mathcal{W}^{\frac{1}{2}}\tilde{\bf x}_j\in {\bf x}_0+ \mathcal{K}_j(\mathcal{A} \mathcal{P}_{\epsilon}^{-1},{\bf r}_0)$.
Then, Lemma \ref{lem:krylov} implies that
\begin{align*}
   ||\mathbf{r}_{j}||_2&=||\mathbf{b}-\mathcal{A} \mathcal{P}_{\epsilon}^{-1} \mathbf{x}_{j}||_2 \\
   &\leq ||\mathbf{b}-\mathcal{A} \mathcal{P}_{\epsilon}^{-1} \mathcal{G}\mathcal{W}^{\frac{1}{2}}\tilde{\bf x}_j||_2\\
   &=||\mathcal{G}\mathcal{W}^{\frac{1}{2}}(\widetilde{\bf b}-\widetilde{\mathcal{B}}\widetilde{\mathcal{H}}_{\epsilon}^{-1}\tilde{\bf x}_j)||_2\\
   &=||\mathcal{G}\mathcal{W}^{\frac{1}{2}}\tilde{\bf r}_j||_2\leq ||\mathcal{G}||_2||\mathcal{W}^{\frac{1}{2}}||_2||\tilde{\bf r}_j||_2=\frac{1}{\sqrt{2}}||\mathcal{W}^{\frac{1}{2}}||_2||\tilde{\bf r}_j||_2.
\end{align*}
The proof is complete.
\end{proof}

The following Lemma establishes that the matrix $\widehat{\mathcal{T}} + \widehat{\mathcal{T}}^\top$ is a symmetric positive semidefinite matrix.
\begin{lemma}\label{lem:T_plus_T_transpose_is_SPD}
    Let $\widehat{\mathcal{T}} = B_{n} \otimes I_{m} + \tau I_{n} \otimes (M_{m}^{-\frac{1}{2}} K_{m} M_{m}^{-\frac{1}{2}}),$ where $B_{n}$ is defined in (\ref{eqn:matrix_B_n}). The matrix $\widehat{\mathcal{T}} + \widehat{\mathcal{T}}^{\top}$ is a symmetric positive semidefinite matrix.
\end{lemma}
\begin{proof}
    Consider $\widehat{\mathcal{T}} + \widehat{\mathcal{T}}^{\top}$, we have
    \begin{eqnarray*}
        \widehat{\mathcal{T}} + \widehat{\mathcal{T}}^{\top} = (B_{n} + B_{n}^{\top}) \otimes I_{m} + 2\tau I_{n} \otimes (M_{m}^{-\frac{1}{2}} K_{m} M_{m}^{-\frac{1}{2}})
    \end{eqnarray*}
    It is straightforward that the matrix $\tau I_{n} \otimes (M_{m}^{-\frac{1}{2}} K_{m} M_{m}^{-\frac{1}{2}})$ is a symmetric positive semidefinite matrix because $M_{m}^{-\frac{1}{2}} K_{m} M_{m}^{-\frac{1}{2}}$ is symmetric positive semidefinite. Also, we know that $B_{n} + B_{n}^{\top}$ is also symmetric positive semidefinite by Lemma 3.4 in \cite{Huang_theta2025} when taking $\theta=1/2$. Therefore, we conclude that $\widehat{\mathcal{T}} + \widehat{\mathcal{T}}^{\top}$ is a symmetric positive semidefinite matrix.
\end{proof}

% Ideal preconditioner
\begin{theorem}\label{thm:spectum_of_H_inv_B}
The matrix $\widetilde{\mathcal{B}}\widetilde{\mathcal{H}}^{-1}$ is unitarily diagonalizable and its eigenvalues satisfy $\sigma(\widetilde{\mathcal{B}}\widetilde{\mathcal{H}}^{-1}) \subseteq \{1+{\bf i}x|x\in[-1,1]\}$, where $\mathbf{i}=\sqrt{-1}$ is the imaginary unit.
\end{theorem}
\begin{proof}

Consider the matrix $\widetilde{\mathcal{B}}\widetilde{\mathcal{H}}^{-1}$,
\begin{eqnarray*}
&&\widetilde{\mathcal{B}}\widetilde{\mathcal{H}}^{-1}\\
&=&
\widehat{\mathcal{B}}\widehat{\mathcal{H}}^{-1}\\
&=&
\begin{bmatrix}
    \widehat{\mathcal{T}} + \alpha I_{mn} & \widehat{\mathcal{T}}^{\top} - \alpha I_{mn}\\
    -\widehat{\mathcal{T}} + \alpha I_{mn} & \widehat{\mathcal{T}}^{\top} + \alpha I_{mn}
\end{bmatrix}
\begin{bmatrix} 
    \widehat{\mathcal{T}} + \alpha I_{mn} & \\
    & \widehat{\mathcal{T}}^{\top} + \alpha {I}_{mn}
\end{bmatrix}^{-1}\\
&=&
\begin{bmatrix}
    I_{mn} & (\widehat{\mathcal{T}}^{\top} - \alpha I_{mn})(\widehat{\mathcal{T}}^{\top} + \alpha {I}_{mn})^{-1}\\
    (-\widehat{\mathcal{T}} + \alpha I_{mn})(\widehat{\mathcal{T}} + \alpha I_{mn})^{-1} & I_{mn}
\end{bmatrix}.
\end{eqnarray*}
Considering the matrix $\widehat{\mathcal{E}} = (-\widehat{\mathcal{T}} + \alpha I_{mn})(\widehat{\mathcal{T}} + \alpha I_{mn})^{-1}$ with its singular value decomposition (i.e. $\widehat{\mathcal{E}} = \mathcal{U} \Sigma \mathcal{V}^{*}$), we have
\begin{eqnarray*}
&&\widetilde{\mathcal{B}}\widetilde{\mathcal{H}}^{-1}\\
&=&
\begin{bmatrix}
    I_{mn} & -\widehat{\mathcal{E}}^{\top}\\
    \widehat{\mathcal{E}} & I_{mn}
\end{bmatrix}\\
&=&
\begin{bmatrix}
\mathcal{V}& \\ &\mathcal{U}
\end{bmatrix}
\begin{bmatrix}
    I_{mn}&-\Sigma^{*}\\\Sigma&I_{mn}
\end{bmatrix}
\begin{bmatrix}
\mathcal{V}^{*}& \\ &\mathcal{U}^{*}
\end{bmatrix}.
\end{eqnarray*}

Denote by 
\begin{eqnarray*}
\mathcal{Q}=\frac{1}{\sqrt{2}}\begin{bmatrix}
I_{mn}&I_{mn}\\-\mathbf{i} I_{mn}& \mathbf{i} I_{mn}
\end{bmatrix}.
\end{eqnarray*}
Note that $\mathcal{Q}$ is a unitary matrix. It holds that
\begin{eqnarray*}
\begin{bmatrix}
I_{mn}&-\Sigma^{*}\\\Sigma&I_{mn}
\end{bmatrix}
&=& \mathcal{Q}\begin{bmatrix}
I_{mn}+\mathbf{i} \Sigma & \\ &I_{mn} - \mathbf{i} \Sigma
\end{bmatrix}
\mathcal{Q}^{*}.
\end{eqnarray*}
Denote $\mathcal{X} =
        \begin{bmatrix}
        \mathcal{V}& \\ &\mathcal{U}
        \end{bmatrix} \mathcal{Q}$.
Consequently, it follows that
\begin{eqnarray*}
\widetilde{\mathcal{B}}\widetilde{\mathcal{H}}^{-1} &=& 
\begin{bmatrix}
\mathcal{V}& \\ &\mathcal{U}
\end{bmatrix}
\mathcal{Q}\begin{bmatrix}
    I_{mn}+\mathbf{i} \Sigma & \\ &I_{mn} - \mathbf{i} \Sigma
\end{bmatrix}
\mathcal{Q}^{*}
\begin{bmatrix}
\mathcal{V}^{*}& \\ &\mathcal{U}^{*}
\end{bmatrix}\\
&=&\mathcal{X}\begin{bmatrix}
    I_{mn}+\mathbf{i} \Sigma & \\ &I_{mn} - \mathbf{i} \Sigma
\end{bmatrix}\mathcal{X}^{*}
\end{eqnarray*}

Clearly, the eigenvalues of  $\widetilde{\mathcal{B}}\widetilde{\mathcal{H}}^{-1}$ lie in $\{1+{\bf i}x|x\in[-||\widehat{\mathcal{E}}||_2,||\widehat{\mathcal{E}}||_2]\}\subset\mathbb{C}$.
Since the matrix $\widehat{\mathcal{T}} + \widehat{\mathcal{T}}^\top$ is positive semidefinite by Lemma \ref{lem:T_plus_T_transpose_is_SPD}, we know from \cite{bai2014} that $\|\widehat{\mathcal{E}}\|_{2} \leq 1$. Therefore, $$\sigma(\widetilde{\mathcal{B}}\widetilde{\mathcal{H}}^{-1})\subseteq\{1+{\bf i}x|x\in[-||\widehat{\mathcal{E}}||_2,||\widehat{\mathcal{E}}||_2]\}\subseteq \{1+{\bf i}x|x\in[-1,1]\}.$$

Moreover, it is trivial to see that $\mathcal{X}$ is unitary. Hence, $\widetilde{\mathcal{B}}\widetilde{\mathcal{H}}^{-1}$ is unitarily diagonalizable.
The proof is complete.
\end{proof}

Consider the matrix $\widetilde{\mathcal{T}} + \alpha B_n^{(2)} \otimes {I}_{m}$, its matrix form can be written as follows.

\begin{equation*}
    \widetilde{\mathcal{T}} + \alpha B_n^{(2)} \otimes {I}_{m} = \begin{bmatrix}
        T_{0} & & &\\
        -T_{1} & T_{0} & &\\
         & \ddots & \ddots & \\
         & & -T_{1} & T_{0}
    \end{bmatrix},
\end{equation*}
where $T_{0} = I_{m} + \left(\frac{\alpha}{2}I_{m}+\frac{\tau}{2} M_{m}^{-\frac{1}{2}} K_{m} M_{m}^{-\frac{1}{2}}\right)$, and $T_{1} = I_{m} - \left(\frac{\alpha}{2}I_{m}+\frac{\tau}{2} M_{m}^{-\frac{1}{2}} K_{m} M_{m}^{-\frac{1}{2}}\right)$. The inverse of $\widetilde{\mathcal{T}} + \alpha B_n^{(2)} \otimes {I}_{m}$ has the form as the following.

\begin{align*}
(\widetilde{\mathcal{T}} + \alpha B_n^{(2)} \otimes I_m)^{-1}
&=
\left(
\begin{bmatrix}
I_m &        &        &        \\
-T_1T_0^{-1} & I_m    &        &        \\
             & \ddots & \ddots &        \\
             &        & -T_1T_0^{-1} & I_m
\end{bmatrix}
(I_n \otimes T_0)
\right)^{-1}
\\
&=
(I_n \otimes T_0^{-1})
\begin{bmatrix}
I_m &        &        &        \\
T_1T_0^{-1} & I_m    &        &        \\
\vdots & \ddots & \ddots &        \\
(T_1T_0^{-1})^{n-1}
& \ldots
& T_1T_0^{-1}
& I_m
\end{bmatrix}.
\end{align*}

% spectrum of T_{1} T_{0}^{-1}
Denote $J_m = T_{1}T_{0}^{-1}$.
\begin{lemma} \label{lem:one_block_matrix_struct}
    Consider $T_{0} = I_{m} + \left(\frac{\alpha}{2}I_{m}+\frac{\tau}{2} M_{m}^{-\frac{1}{2}} K_{m} M_{m}^{-\frac{1}{2}}\right)$, and $T_{1} = I_{m} - \left(\frac{\alpha}{2}I_{m}+\frac{\tau}{2} M_{m}^{-\frac{1}{2}} K_{m} M_{m}^{-\frac{1}{2}}\right)$, then for $\epsilon \in (0,1]$
    \begin{eqnarray*}
        (\widetilde{\mathcal{T}} + \alpha B_n^{(2)} \otimes {I}_{m})(\widetilde{\mathcal{C}}_{\epsilon} + \alpha C_{\epsilon,n}^{(2)} \otimes {I}_{m})^{-1} \\
        = \begin{bmatrix}
            (I_{m}-\epsilon J_{m}^n)^{-1}& \epsilon J_{m}^{n-1}(I_{m}-\epsilon J_{m}^n)^{-1}&\cdots&\epsilon J_{m}(I_{m}-\epsilon J_{m}^n)^{-1}\\
            &I_{m}&&\\
            &&\ddots&\\
            &&&I_{m}
        \end{bmatrix}.
    \end{eqnarray*}
\end{lemma}
\begin{proof}
    Note that:
    \begin{align}\label{eqn:C_frak}
        \mathfrak{C} = \widetilde{\mathcal{C}}_{\epsilon} + \alpha C_{\epsilon,n}^{(2)} \otimes {I}_{m} = \begin{bmatrix}
            T_0&&&-\epsilon T_{1}\\
            -T_1&T_0&&\\
            &\ddots&\ddots&\\
            &&-T_{1}&T_{0}
        \end{bmatrix},
    \end{align} and
    \begin{align}\label{eqn:T_frak}
        \mathfrak{T} = \widetilde{\mathcal{T}} + \alpha B_n^{(2)} \otimes {I}_{m} = \
        \begin{bmatrix}
            T_0&&\\
            -T_1&T_0&&\\
            &\ddots&\ddots&\\
            &&-T_{1}&T_{0}
        \end{bmatrix}.
    \end{align}
    We can rewrite $\mathfrak{T}$ and $\mathfrak{C}$ into the form of $\mathfrak{T} = \widetilde{\mathfrak{T}}(I_{n}\otimes T_{0})$ and $\mathfrak{C} = \widetilde{\mathfrak{C}}(I_{n}\otimes T_{0})$, where 
    \begin{equation}\label{eqn:T_C_frac_tilde}
        \widetilde{\mathfrak{T}} = \begin{bmatrix}
            I_{m}&&&\\
            -T_{1}T_{0}^{-1}&I_{m}&&\\
            &\ddots&\ddots&\\
            &&-T_{1}T_{0}^{-1}&I_{m}
        \end{bmatrix},\quad \widetilde{\mathfrak{C}} = \begin{bmatrix}
            I_{m}&&&-\epsilon T_{1}T_{0}^{-1}\\
            -T_{1}T_{0}^{-1}&I_{m}&&\\
            &\ddots&\ddots&\\
            &&-T_{1}T_{0}^{-1}&I_{m}
        \end{bmatrix}.
    \end{equation}
    Consider $(\widetilde{\mathcal{C}}_{\epsilon} + \alpha C_{\epsilon,n}^{(2)} \otimes {I}_{m})(\widetilde{\mathcal{T}} + \alpha B_n^{(2)} \otimes {I}_{m})^{-1}$, we have
    \begin{align*}
        (\widetilde{\mathcal{C}}_{\epsilon} + \alpha C_{\epsilon,n}^{(2)} \otimes {I}_{m})(\widetilde{\mathcal{T}} + \alpha B_n^{(2)} \otimes {I}_{m})^{-1} &= \mathfrak{CT^{-1}}\\
        &= \widetilde{\mathfrak{C}}\widetilde{\mathfrak{T}}^{-1}\\
        &= \begin{bmatrix}
            I_{m} - \epsilon J_{m}^{n} & -\epsilon J_{m}^{n-1}&\cdots&-\epsilon J_{m}^2&-\epsilon J_{m}\\
            &I_{m}&&&\\
            &&\ddots&&\\
            &&&I_{m}&\\
            &&&&I_{m}
        \end{bmatrix},
    \end{align*} with $J_m = T_{1}T_{0}^{-1}$.
    Therefore, we have the following result:
    \begin{align*}
        &(\widetilde{\mathcal{T}} + \alpha B_n^{(2)} \otimes {I}_{m})(\widetilde{\mathcal{C}}_{\epsilon} + \alpha C_{\epsilon,n}^{(2)} \otimes {I}_{m})^{-1} \\
        &= \mathfrak{TC^{-1}}\\
        &= (\mathfrak{CT^{-1}})^{-1}\\
        &= \begin{bmatrix}
            (I_{m} - \epsilon J_{m}^{n})^{-1}& \epsilon J_{m}^{n-1}(I_{m} - \epsilon J_{m}^{n})^{-1}& \cdots & \epsilon J_{m}^2 (I_{m} - \epsilon J_{m}^{n})^{-1}& \epsilon J_{m} (I_{m} - \epsilon J_{m}^{n})^{-1}\\
            & I_{m}&&&\\
            &&\ddots&&\\
            &&&I_{m}&\\
            &&&&I_{m}
        \end{bmatrix}.
    \end{align*} The proof is complete.
\end{proof}

\begin{remark}\label{remark:R2_block}
    Similar results of Lemma \ref{lem:one_block_matrix_struct} can be obtained with 
    \begin{align*}
        &(\widetilde{\mathcal{T}}^{\top} + \alpha (B_n^{(2)})^{\top} \otimes {I}_{m})(\widetilde{\mathcal{C}}_{\epsilon}^{\top} + \alpha (C_{\epsilon,n}^{(2)})^{\top} \otimes {I}_{m})^{-1} \\
        &= \begin{bmatrix}
            I_{m}&&&\\
            &\ddots&&\\
            &&I_{m}&\\
            \epsilon J_{m}(I_{m} - \epsilon J_{m}^{n})^{-1} &\cdots&\epsilon J_{m}^{n-1}(I_{m} - \epsilon J_{m}^{n})^{-1}&(I_{m} - \epsilon J_{m}^{n})^{-1}
        \end{bmatrix}.
    \end{align*}
\end{remark}

\begin{lemma}\label{lem:T1T0_inv_spect}
The matrix
$J_m=T_1T_0^{-1}$
is (real) symmetric, and its eigenvalues satisfy
\[
-1<\lambda(J_m)<1.
\]
\end{lemma}

\begin{proof}
    Since the matrix $\frac{\alpha}{2}I_{m}+\frac{\tau}{2} M_{m}^{-\frac{1}{2}} K_{m} M_{m}^{-\frac{1}{2}}$ is symmetric positive definite matrix, each of its eigenvalues can be
written as $\nu>0$. Since $T_0$ and $T_1$ are matrix functions of this same
symmetric matrix, they are simultaneously orthogonally
diagonalizable. Consequently, $J_m=T_1T_0^{-1}$ is real symmetric,
and its corresponding eigenvalues are
\begin{equation*}
    \lambda(J_m)
    =
    \lambda(T_1T_0^{-1})
    =
    \frac{1-\nu}{1+\nu}.
\end{equation*}
We have
\begin{align*}
    \lambda(J_m)
    =
    \frac{1-\nu}{1+\nu}
    =
    \frac{2}{1+\nu}-1
    >
    -1.
\end{align*}
Also,
\begin{align*}
    \lambda(J_m)
    =
    \frac{1-\nu}{1+\nu}
    =
    1-\frac{2\nu}{1+\nu}
    <
    1.
\end{align*}
Therefore,
\begin{align*}
    -1<\lambda(J_m)<1.
\end{align*}
The proof is complete.
\end{proof}

\begin{lemma}\label{lem:eig_of_I_minus_eps_J}
Let $\epsilon\in(0,1]$. Then the matrix
$I_m-\epsilon J_m^n$ is symmetric positive definite and hence
nonsingular. Moreover, every eigenvalue of
$I_m-\epsilon J_m^n$ satisfies
\begin{equation*}
    1-\epsilon
    <
    \lambda(I_m-\epsilon J_m^n)
    <
    1+\epsilon.
\end{equation*}
\end{lemma}

\begin{proof}
By Lemma~\ref{lem:T1T0_inv_spect}, the matrix $J_m$ is real
symmetric and
$\sigma(J_m)\subset(-1,1).$
Thus, $J_m^n$ is also real symmetric. For every
$\mu\in\lambda(J_m)$, the corresponding eigenvalue of
$I_m-\epsilon J_m^n$ is
$1-\epsilon\mu^n.$
Since $|\mu|<1$, we have
$-1<\mu^n<1.$
Therefore,
\[
    1-\epsilon
    <
    1-\epsilon\mu^n
    <
    1+\epsilon.
\]
In particular,
\[
    1-\epsilon\mu^n>0
\]
for every $\epsilon\in(0,1]$. Notice that this remains strictly
positive when $\epsilon=1$ because $|\mu|<1$. Hence,
$I_m-\epsilon J_m^n$ is symmetric positive definite and therefore
nonsingular.
The proof is complete.
\end{proof}

Before analyzing the final preconditioner, we examine the spectral relationship between $\widetilde{\mathcal{H}}$ and its approximation $\widetilde{\mathcal{H}}_{\epsilon}$. The following theorem shows that
$\widetilde{\mathcal H}\widetilde{\mathcal H}_\epsilon^{-1}$ is a
low-rank perturbation of the identity whose eigenvalues are tightly
clustered around $1$.

\begin{theorem}\label{thm:prop_of_H_eps_inv_H}
Let $0<\epsilon<1$. Then the following statements concerning
$\widetilde{\mathcal H}\widetilde{\mathcal H}_\epsilon^{-1}$ hold.
\begin{enumerate}[(i)]
    \item
    \begin{equation*}
        \operatorname{rank}\left(
        \widetilde{\mathcal H}
        \widetilde{\mathcal H}_\epsilon^{-1}
        -I_{2mn}\right)
        =
        2\operatorname{rank}(J_m)
        \leq 2m.
    \end{equation*}
    Consequently,
    $\widetilde{\mathcal H}\widetilde{\mathcal H}_\epsilon^{-1}$
    has at least $2(n-1)m$ eigenvalues equal to $1$. All its nonunit eigenvalues belong to
    \begin{equation*}
        \left(
        \frac{1}{1+\epsilon},
        \frac{1}{1-\epsilon}
        \right).
    \end{equation*}

    If $J_m$ is nonsingular, then
    \begin{equation*}
        \operatorname{rank}\left(
        \widetilde{\mathcal H}
        \widetilde{\mathcal H}_\epsilon^{-1}
        -I_{2mn}\right)=2m,
    \end{equation*}
    and
    $\widetilde{\mathcal H}\widetilde{\mathcal H}_\epsilon^{-1}$
    has exactly $2(n-1)m$ eigenvalues equal to $1$.

    \item
    Given any $\eta\in(0,1)$, for every
    $\epsilon\in(0,\eta]$, we have
    \begin{equation*}
        \max_{\lambda\in
        \sigma(\widetilde{\mathcal H}
        \widetilde{\mathcal H}_\epsilon^{-1})}
        |\lambda-1|
        \leq
        \frac{\epsilon}{1-\eta}.
    \end{equation*}
\end{enumerate}
\end{theorem}

\begin{proof}
Define
\begin{align*}
    \mathcal R_1
    &:=
    (\widetilde{\mathcal T}
    +\alpha B_n^{(2)}\otimes I_m)
    (\widetilde{\mathcal C}_\epsilon
    +\alpha C_{\epsilon,n}^{(2)}\otimes I_m)^{-1}
    -I_{mn}.
\end{align*}
It follows from Lemma~\ref{lem:one_block_matrix_struct} that
\begin{equation*}
    \mathcal R_1
    =
    \epsilon
    \begin{bmatrix}
        J_m^n(I_m-\epsilon J_m^n)^{-1}
        &
        J_m^{n-1}(I_m-\epsilon J_m^n)^{-1}
        &
        \cdots
        &
        J_m(I_m-\epsilon J_m^n)^{-1}
        \\
        & O_m & &\\
        & & \ddots &\\
        & & & O_m
    \end{bmatrix}.
\end{equation*}
Since $I_m-\epsilon J_m^n$ is nonsingular by
Lemma~\ref{lem:eig_of_I_minus_eps_J}, and since the first block row
contains the block
\[
    J_m(I_m-\epsilon J_m^n)^{-1},
\]
we obtain
\begin{equation*}
    \operatorname{rank}(\mathcal R_1)
    =
    \operatorname{rank}(J_m).
\end{equation*}
Indeed, every block in the first block row contains a left factor
$J_m$, so
\[
    \operatorname{rank}(\mathcal R_1)
    \leq \operatorname{rank}(J_m),
\]
whereas the last block satisfies
\[
    \operatorname{rank}\left(
    J_m(I_m-\epsilon J_m^n)^{-1}\right)
    =
    \operatorname{rank}(J_m),
\]
which gives the reverse inequality.

Similarly, define
\begin{align*}
    \mathcal R_2
    &:=
    (\widetilde{\mathcal T}^{\top}
    +\alpha(B_n^{(2)})^{\top}\otimes I_m)
    (\widetilde{\mathcal C}_\epsilon^{\top}
    +\alpha(C_{\epsilon,n}^{(2)})^{\top}\otimes I_m)^{-1}
    -I_{mn}.
\end{align*}
The analogous block representation gives
\begin{equation*}
    \operatorname{rank}(\mathcal R_2)
    =
    \operatorname{rank}(J_m).
\end{equation*}
Because
\begin{equation*}
    \widetilde{\mathcal H}
    \widetilde{\mathcal H}_\epsilon^{-1}
    -I_{2mn}
    =
    \begin{bmatrix}
        \mathcal R_1 & 0\\
        0 & \mathcal R_2
    \end{bmatrix},
\end{equation*}
we obtain
\begin{align*}
    \operatorname{rank}\left(
    \widetilde{\mathcal H}
    \widetilde{\mathcal H}_\epsilon^{-1}
    -I_{2mn}\right)
    &=
    \operatorname{rank}(\mathcal R_1)
    +\operatorname{rank}(\mathcal R_2)\\
    &=
    2\operatorname{rank}(J_m)
    \leq 2m.
\end{align*}
It follows that
$\widetilde{\mathcal H}\widetilde{\mathcal H}_\epsilon^{-1}$
has at least
\[
    2mn-2m=2(n-1)m
\]
eigenvalues equal to $1$.

More precisely, using the block triangular forms from
Lemma~\ref{lem:one_block_matrix_struct} and its transpose analogue,
we obtain
\begin{equation}\label{eqn:spectrum_H_H_eps}
\begin{split}
    &\det\left(
    zI_{2mn}
    -
    \widetilde{\mathcal H}
    \widetilde{\mathcal H}_\epsilon^{-1}
    \right)\\
    &\qquad=
    (z-1)^{2(n-1)m}
    \left[
    \det\left(
    zI_m-(I_m-\epsilon J_m^n)^{-1}
    \right)
    \right]^2.
\end{split}
\end{equation}
Thus, counting algebraic multiplicities, the eigenvalues consist of
$2(n-1)m$ prescribed eigenvalues equal to $1$, together with two
copies of every eigenvalue of $(I_m-\epsilon J_m^n)^{-1}$.

Let $\mu\in\sigma(J_m)$. The corresponding eigenvalue of
$(I_m-\epsilon J_m^n)^{-1}$ is
\begin{equation*}
    \lambda=\frac{1}{1-\epsilon\mu^n}.
\end{equation*}
By Lemma~\ref{lem:T1T0_inv_spect}, $|\mu|<1$, and hence
\begin{equation*}
    1-\epsilon
    <
    1-\epsilon\mu^n
    <
    1+\epsilon.
\end{equation*}
Since $0<\epsilon<1$, all three terms are positive. Taking
reciprocals gives
\begin{equation*}
    \frac{1}{1+\epsilon}
    <
    \frac{1}{1-\epsilon\mu^n}
    <
    \frac{1}{1-\epsilon}.
\end{equation*}
Thus, all eigenvalues different from $1$ belong to
\[
    \left(
    \frac{1}{1+\epsilon},
    \frac{1}{1-\epsilon}
    \right).
\]

If $J_m$ is nonsingular, then $\mu\neq0$ for every
$\mu\in\lambda(J_m)$. Therefore,
\[
    \frac{1}{1-\epsilon\mu^n}\neq1.
\]
In this case, the only eigenvalues equal to $1$ in
\eqref{eqn:spectrum_H_H_eps} are the prescribed
$2(n-1)m$ eigenvalues, and the rank of the perturbation is exactly
$2m$.

Finally, for every nonunit eigenvalue
\[
    \lambda=\frac{1}{1-\epsilon\mu^n},
\]
we have
\begin{align*}
    |\lambda-1|
    &=
    \left|
    \frac{1}{1-\epsilon\mu^n}-1
    \right|\\
    &=
    \frac{\epsilon|\mu|^n}
    {|1-\epsilon\mu^n|}\\
    &\leq
    \frac{\epsilon|\mu|^n}
    {1-\epsilon|\mu|^n}\\
    &\leq
    \frac{\epsilon}{1-\epsilon}\\
    &\leq
    \frac{\epsilon}{1-\eta},
\end{align*}
where the last inequality follows from
$0<\epsilon\leq\eta<1$. For the eigenvalues equal to $1$, the
estimate is immediate. Therefore,
\begin{equation*}
    \max_{\lambda\in
    \sigma(\widetilde{\mathcal H}
    \widetilde{\mathcal H}_\epsilon^{-1})}
    |\lambda-1|
    \leq
    \frac{\epsilon}{1-\eta}.
\end{equation*}
The proof is complete.
\end{proof}

% lemma: 2-norm of block 1
\begin{lemma}\label{lem:2_norm_T_C_inv_minus_I}
    Given any constant $\eta \in (0,1)$, for $\epsilon \in (0,\eta]$, we have
    \begin{equation*}
        \| (\widetilde{\mathcal{T}} + \alpha B_{n}^{(2)} \otimes I_{m})(\widetilde{\mathcal{C}}_{\epsilon} + \alpha C_{\epsilon,n}^{(2)} \otimes {I}_{m})^{-1} - I_{mn} \|_{2} \leq \frac{\epsilon \sqrt{n}}{1-\eta}.
    \end{equation*}
\end{lemma}
\begin{proof}
    
Since $I_m-\epsilon J_m^n$ is nonsingular by
Lemma~\ref{lem:eig_of_I_minus_eps_J}, we have
\begin{align*}
        (I_{m}-\epsilon J_{m}^n)^{-1} - I_{m} &=
        - I_{m} + (I_{m}-\epsilon J_{m}^n)^{-1} \\
        &= -(I_{m}-\epsilon J_{m}^n)(I_{m}-\epsilon J_{m}^n)^{-1}+(I_{m}-\epsilon J_{m}^n)^{-1} \\
        &= (-I_{m}+\epsilon J_{m}^n+I_{m})(I_{m}-\epsilon J_{m}^n)^{-1}\\
        &= \epsilon J_{m}^n(I_{m}-\epsilon J_{m}^n)^{-1}
    \end{align*}

    Since $J_{m}$ is real symmetric, it admits an orthogonal
diagonalization $J_{m} = Q_{m}\Lambda_{J_{m}}Q_{m}^{\top}$, where $Q_{m}$ is orthogonal. Combining this identity with Lemma \ref{lem:one_block_matrix_struct} gives
\begin{align*}
&(\widetilde{\mathcal{T}} + \alpha B_n^{(2)} \otimes I_m)
(\widetilde{\mathcal{C}}_\epsilon + \alpha C_{\epsilon,n}^{(2)}
\otimes I_m)^{-1} - I_{mn} \\
&= \begin{bmatrix}
            (I_{m}-\epsilon J_{m}^n)^{-1} - I_{m}& \epsilon J_{m}^{n-1}(I_{m}-\epsilon J_{m}^n)^{-1}&\cdots&\epsilon J_{m}(I_{m}-\epsilon J_{m}^n)^{-1}\\
            &O_{m}&&\\
            &&\ddots&\\
            &&&O_{m}
        \end{bmatrix}\\
&=
\begin{bmatrix}
\epsilon J_m^n(I_m-\epsilon J_m^n)^{-1}
&
\epsilon J_m^{n-1}(I_m-\epsilon J_m^n)^{-1}
&
\cdots
&
\epsilon J_m(I_m-\epsilon J_m^n)^{-1}
\\
&O_m&&\\
&&\ddots&\\
&&&O_m
\end{bmatrix} \\
&= \epsilon(I_n\otimes Q_m) 
\begin{bmatrix}
    \Lambda_{J_m}^n(I_m-\epsilon\Lambda_{J_m}^n)^{-1} & \Lambda_{J_m}^{n-1}(I_m-\epsilon\Lambda_{J_m}^n)^{-1} & \cdots & \Lambda_{J_m}(I_m-\epsilon\Lambda_{J_m}^n)^{-1} \\
    & O_m & & \\
    & & \ddots & \\
    & & & O_m
\end{bmatrix} \\
&\quad \times (I_n\otimes Q_m)^{\top},
\end{align*}
where $O_{m}$ denotes the $m\times m$ zero matrix.
    
Because $I_n\otimes Q_m$ is orthogonal, the spectral norm is
orthogonally invariant. Therefore,
\begin{align*}
&\left\|
(\widetilde{\mathcal{T}}+\alpha B_n^{(2)}\otimes I_m)
(\widetilde{\mathcal{C}}_\epsilon
+\alpha C_{\epsilon,n}^{(2)}\otimes I_m)^{-1}
-I_{mn}
\right\|_2\\
&=
\epsilon
\left\|
\begin{bmatrix}
\Lambda_{J_m}^n(I_m-\epsilon\Lambda_{J_m}^n)^{-1}
&
\Lambda_{J_m}^{n-1}(I_m-\epsilon\Lambda_{J_m}^n)^{-1}
&
\cdots
&
\Lambda_{J_m}(I_m-\epsilon\Lambda_{J_m}^n)^{-1}
\end{bmatrix}
\right\|_2\\
&=
\epsilon
\sqrt{
\left\|
\sum_{k=1}^n
\left(
\Lambda_{J_m}^k
(I_m-\epsilon\Lambda_{J_m}^n)^{-1}
\right)^2
\right\|_2
}\\
&=
\epsilon
\max_{\lambda\in\sigma(J_m)}
\frac{
\left(\sum_{k=1}^n|\lambda|^{2k}\right)^{1/2}
}{
|1-\epsilon\lambda^n|
}.
\end{align*}
Here, the third equality follows by multiplying the block row by
its transpose and using the fact that all its diagonal blocks are
real diagonal matrices.

By Lemma~\ref{lem:T1T0_inv_spect}, every
$\lambda\in\sigma(J_m)$ satisfies $|\lambda|<1$. Hence,
% \begin{equation*}
$|1-\epsilon\lambda^n|
\geq
1-\epsilon|\lambda|^n
\geq
1-\epsilon,$
% \end{equation*}
and
% \begin{equation*}
$\sum_{k=1}^n|\lambda|^{2k}\leq n.$
% \end{equation*}
Consequently,
\begin{align*}
&\left\|
(\widetilde{\mathcal{T}}+\alpha B_n^{(2)}\otimes I_m)
(\widetilde{\mathcal{C}}_\epsilon
+\alpha C_{\epsilon,n}^{(2)}\otimes I_m)^{-1}
-I_{mn}
\right\|_2\\
&\leq
\frac{\epsilon\sqrt n}{1-\epsilon}
\leq
\frac{\epsilon\sqrt n}{1-\eta},
\end{align*}
where the last inequality follows from
$\epsilon\leq\eta<1$. The proof is complete.
\end{proof}

% remark: 2-norm of block 2
\begin{remark}\label{rmk:2_norm_T_C_inv_minus_I_transpose}
    Note that the result and the proof of $\| (\widetilde{\mathcal{T}}^{\top} + \alpha (B_{n}^{(2)})^{\top} \otimes I_{m})(\widetilde{\mathcal{C}}_{\epsilon}^{\top} + \alpha (C_{\epsilon,n}^{(2)})^{\top} \otimes {I}_{m})^{-1} - I_{mn} \|_{2}$ is the same as Lemma \ref{lem:2_norm_T_C_inv_minus_I}. Given any constant $\eta \in (0,1)$, for any $\epsilon \in (0,\eta]$, we have
    \begin{equation*}
        \| (\widetilde{\mathcal{T}}^{\top} + \alpha (B_{n}^{(2)})^{\top} \otimes I_{m})(\widetilde{\mathcal{C}}_{\epsilon}^{\top} + \alpha (C_{\epsilon,n}^{(2)})^{\top} \otimes {I}_{m})^{-1} - I_{mn} \|_{2} \leq \frac{ \epsilon \sqrt{n}}{1-\eta}.
    \end{equation*}
\end{remark}

% lemma: 2-norm of AP_{\eps}^{-1}
\begin{lemma}\label{lem:2_norm_B_H_eps_inv}
     Given any $\eta \in (0,1)$, choose $\epsilon \in (0,\eta]$. Then,
    \begin{equation*}
        \| \widetilde{\mathcal{B}}\widetilde{\mathcal{H}}_{\epsilon}^{-1}\|_{2} \leq \sqrt{2} \left(1 + \frac{\epsilon \sqrt{n}}{1-\eta}\right).
    \end{equation*}
\end{lemma}
\begin{proof}
    \begin{eqnarray*}
         \|  \widetilde{\mathcal{B}}\widetilde{\mathcal{H}}_{\epsilon}^{-1} \|_{2}
         &=&  
         \| \widetilde{\mathcal{B}}\widetilde{\mathcal{H}} ^{-1}\widetilde{\mathcal{H}}\widetilde{\mathcal{H}}_{\epsilon}^{-1} \|_{2} \\
         &\leq&
         \| \widetilde{\mathcal{B}}\widetilde{\mathcal{H}}^{-1} \|_{2} \| \widetilde{\mathcal{H}}\widetilde{\mathcal{H}}_{\epsilon}^{-1} \|_{2} \\
         &\leq&
         (\| I_{2mn} \|_{2} + \| \widetilde{\mathcal{H}}\widetilde{\mathcal{H}}_{\epsilon}^{-1} - I_{2mn} \|_{2}) \|\widetilde{\mathcal{B}}\widetilde{\mathcal{H}}^{-1} \|_{2}.
    \end{eqnarray*}
Since 
\begin{eqnarray*}
   &&\widetilde{\mathcal{H}}\widetilde{\mathcal{H}}_{\epsilon}^{-1} - I_{2mn}\\
   &=&  \begin{bmatrix}
            (\widetilde{\mathcal{T}} + \alpha B_{n}^{(2)} \otimes I_{m})(\widetilde{\mathcal{C}}_{\epsilon} + \alpha C_{\epsilon,n}^{(2)} \otimes {I}_{m})^{-1}& \\
             & (\widetilde{\mathcal{T}}^{\top} + \alpha (B_n^{(2)})^{\top} \otimes {I}_{m})(\widetilde{\mathcal{C}}_{\epsilon}^{\top} + \alpha (C_{\epsilon,n}^{(2)})^{\top} \otimes {I}_{m})^{-1}
        \end{bmatrix}\\
    && - \begin{bmatrix}
            I_{mn}& \\
             &  I_{mn}
    \end{bmatrix},
\end{eqnarray*}
Lemma \ref{lem:2_norm_T_C_inv_minus_I} and Remark \ref{rmk:2_norm_T_C_inv_minus_I_transpose} imply that
     \begin{equation*}
        \| \widetilde{\mathcal{H}}\widetilde{\mathcal{H}}_{\epsilon}^{-1} - I_{2mn} \|_{2} \leq \frac{\epsilon \sqrt{n}}{1-\eta}.
    \end{equation*}
Therefore,
    \begin{eqnarray*}
        \| \widetilde{\mathcal{B}}\widetilde{\mathcal{H}}_{\epsilon}^{-1} \|_{2}
        &\leq&
        \left(1 + \frac{ \epsilon \sqrt{n}}{1-\eta}\right) \|  \widetilde{\mathcal{B}}\widetilde{\mathcal{H}}^{-1} \|_{2}.
    \end{eqnarray*}
    From Theorem \ref{thm:spectum_of_H_inv_B}, we know that $\sigma(\widetilde{\mathcal{B}}\widetilde{\mathcal{H}} ^{-1} ) \subseteq\{1+{\bf i}x|x\in[-1,1]\}$ and that $\widetilde{\mathcal{B}}\widetilde{\mathcal{H}} ^{-1} $ is unitarily diagonalizable, which implies $\widetilde{\mathcal{B}}\widetilde{\mathcal{H}} ^{-1} $ is normal, and it gives $\|\widetilde{\mathcal{B}}\widetilde{\mathcal{H}} ^{-1} \|_{2} = \rho(\widetilde{\mathcal{B}}\widetilde{\mathcal{H}} ^{-1} ) \leq \sqrt{2}$, where $\rho(\cdot)$ denotes the spectral radius. Therefore,
    \begin{eqnarray*}
        \| \widetilde{\mathcal{B}}\widetilde{\mathcal{H}}_{\epsilon}^{-1} \|_{2}
        &\leq&
        \sqrt{2} \left(1 + \frac{ \epsilon \sqrt{n}}{1-\eta}\right).
    \end{eqnarray*}
    The proof is complete.
\end{proof}

For any matrix $\mathcal{K} \in \mathbb{R}^{q \times q}$ with arbitrary $q$, denote
\begin{eqnarray*}
    \mathbb{H}(\mathcal{K}) := \frac{\mathcal{K}+\mathcal{K}^{\top}}{2}.
\end{eqnarray*}

% lemma: 2-norm of \mathcal{P} \mathcal{P}_{\eps}^{-1}
\begin{lemma}\label{lem:2_norm_B_sym_H_eps_inv_minus_I}
    Given $\eta \in (0,1)$, for any $\epsilon \in (0,\eta]$, we have 
    \begin{equation*}
        \|\mathbb{H}(\widetilde{\mathcal{B}}\widetilde{\mathcal{H}}_{\epsilon}^{-1}-I_{2mn}) \|_{2} \leq \frac{2  \epsilon\sqrt{n}}{1-\eta}.
    \end{equation*}
\end{lemma}
\begin{proof}
    Denote
    \begin{eqnarray*}
        \mathcal{R}_1 &=& (\widetilde{\mathcal{T}} + \alpha B_{n}^{(2)} \otimes I_{m})(\widetilde{\mathcal{C}}_{\epsilon} + \alpha C_{\epsilon,n}^{(2)} \otimes {I}_{m})^{-1} - I_{mn},
        \end{eqnarray*}
        which can be found in the proof of Lemma \ref{lem:2_norm_T_C_inv_minus_I}. Similarly, denote
        \begin{eqnarray*}
        \mathcal{R}_{2} &=& (\widetilde{\mathcal{T}}^{\top} + \alpha (B_{n}^{(2)})^{\top} \otimes I_{m})(\widetilde{\mathcal{C}}_{\epsilon}^{\top} + \alpha (C_{\epsilon,n}^{(2)})^{\top} \otimes {I}_{m})^{-1} - I_{mn}.
    \end{eqnarray*}

    Recall the matrix $\widehat{\mathcal{E}} = (-\widehat{\mathcal{T}} + \alpha I_{mn})(\widehat{\mathcal{T}} + \alpha I_{mn})^{-1}$ that defined in the proof of Theorem \ref{thm:spectum_of_H_inv_B}. Then,
    \begin{align*}
        \widetilde{\mathcal{B}}\widetilde{\mathcal{H}}_{\epsilon}^{-1} &= \widetilde{\mathcal{B}}\widetilde{\mathcal{H}}^{-1}\widetilde{\mathcal{H}}\widetilde{\mathcal{H}}_{\epsilon}^{-1}\\
        &= \widehat{\mathcal{B}}\widehat{\mathcal{H}}^{-1}\widetilde{\mathcal{H}}\widetilde{\mathcal{H}}_{\epsilon}^{-1}\\
        &=\begin{bmatrix}
            I_{mn} & -\widehat{\mathcal{E}}^{\top}\\
            \widehat{\mathcal{E}} & I_{mn}
        \end{bmatrix}
        \begin{bmatrix}
            I_{mn} + \mathcal{R}_{1} & \\
             & I_{mn} + \mathcal{R}_{2}
        \end{bmatrix}\\
        &= \begin{bmatrix}
            I_{mn} + \mathcal{R}_{1} & -\widehat{\mathcal{E}}^{\top}(I_{mn} + \mathcal{R}_{2})\\
            \widehat{\mathcal{E}}(I_{mn} + \mathcal{R}_{1}) & I_{mn} + \mathcal{R}_{2}
        \end{bmatrix}.
    \end{align*}
    By simple calculation, we get
    \begin{eqnarray*}
        &&\mathbb{H}(\widetilde{\mathcal{B}}\widetilde{\mathcal{H}}_{\epsilon}^{-1}-I_{2mn})\\
        &=&
        \frac{1}{2}
        \begin{bmatrix}
            \mathcal{R}_1+\mathcal{R}_1^{\top} & (\widehat{\mathcal{E}} \mathcal{R}_1 - \mathcal{R}_2^{\top}\widehat{\mathcal{E}})^{\top}\\
            \widehat{\mathcal{E}} \mathcal{R}_1 - \mathcal{R}_2^{\top}\widehat{\mathcal{E}} & \mathcal{R}_2+\mathcal{R}_2^{\top} 
        \end{bmatrix}
       \\
        &=&
        \frac{1}{2}
        \begin{bmatrix}
          \mathcal{R}_1+\mathcal{R}_1^{\top} & \\
             & \mathcal{R}_2+\mathcal{R}_2^{\top} 
        \end{bmatrix}
        + \frac{1}{2}
        \begin{bmatrix}
             &(\widehat{\mathcal{E}} \mathcal{R}_1 - \mathcal{R}_2^{\top}\widehat{\mathcal{E}})^{\top}\\
           \widehat{\mathcal{E}} \mathcal{R}_1 - \mathcal{R}_2^{\top}\widehat{\mathcal{E}}  & 
        \end{bmatrix}.
    \end{eqnarray*}

    By Lemma \ref{lem:2_norm_T_C_inv_minus_I} and Remark \ref{rmk:2_norm_T_C_inv_minus_I_transpose}, we get
    \begin{eqnarray*} %\| \|_{2}
        &&\frac{1}{2} \left\| 
        \begin{bmatrix}
            \mathcal{R}_{1}+\mathcal{R}_{1}^{\top} & \\
             & \mathcal{R}_{2}+\mathcal{R}_{2}^{\top}
        \end{bmatrix} \right\|_{2}\\
        &\leq& \frac{1}{2} \max \{\| \mathcal{R}_{1}+\mathcal{R}_{1}^{\top} \|_{2}, \| \mathcal{R}_{2}+\mathcal{R}_{2}^{\top} \|_{2} \}\\
        &\leq& \frac{1}{2} \max \{\| \mathcal{R}_{1} \|_{2} + \| \mathcal{R}_{1}^{\top} \|_{2}, \| \mathcal{R}_{2} \|_{2} + \| \mathcal{R}_{2}^{\top} \|_{2} \}\\
        &=& \max\{\| \mathcal{R}_{1} \|_{2}, \| \mathcal{R}_{2} \|_{2} \}\\
        &\leq& \frac{\epsilon \sqrt{n}}{1-\eta}.
    \end{eqnarray*}

     Note that $\| \widehat{\mathcal{E}} \|_{2} \leq 1$ from the result in \cite{bai2014}. Then,
    \begin{eqnarray*}
        &&\frac{1}{2} \left\|
        \begin{bmatrix}
             &(\widehat{\mathcal{E}} \mathcal{R}_1 - \mathcal{R}_2^{\top}\widehat{\mathcal{E}})^{\top}\\
           \widehat{\mathcal{E}} \mathcal{R}_1 - \mathcal{R}_2^{\top}\widehat{\mathcal{E}}  & 
        \end{bmatrix}
    \right\|_{2}\\
        &\leq&
        \frac{1}{2} \max\{ \| (\widehat{\mathcal{E}} \mathcal{R}_1 - \mathcal{R}_2^{\top}\widehat{\mathcal{E}})^{\top} \|_{2}, \| \widehat{\mathcal{E}} \mathcal{R}_1 - \mathcal{R}_2^{\top}\widehat{\mathcal{E}} \|_{2} \}\\
        &=& \frac{1}{2} \| \widehat{\mathcal{E}} \mathcal{R}_1 - \mathcal{R}_2^{\top}\widehat{\mathcal{E}} \|_{2}\\
        %&\leq& \frac{1}{2} (\| \mathcal{R}_{2} \|_{2} \| \mathcal{E} \|_{2} + \| \mathcal{E} \|_{2} \| \mathcal{R}_{1} \|_{2})\\
        &\leq& \frac{1}{2} (\| \mathcal{R}_{2} \|_{2} \| \widehat{\mathcal{E}} \|_{2} + \| \widehat{\mathcal{E}} \|_{2} \| \mathcal{R}_{1} \|_{2})\\
        &\leq& \frac{1}{2} \left( \frac{ \epsilon \sqrt{n}}{1-\eta} + \frac{\epsilon \sqrt{n}}{1-\eta} \right)\\
        &=& \frac{ \epsilon \sqrt{n}}{1-\eta}.
    \end{eqnarray*}
    Therefore, it is clear that
    \begin{equation*}
        \|\mathbb{H}(\widetilde{\mathcal{B}}\widetilde{\mathcal{H}}_{\epsilon}^{-1}-I_{2mn}) \|_{2} \leq \frac{2 \epsilon\sqrt{n}}{1-\eta}.
    \end{equation*}
    The proof is complete.
\end{proof}

% lemma: GMRES conv original
\begin{lemma}\cite{Beckermann_2005}\label{lem:gmres_conv_original}
    Let $\Xi \mathbf{q} = \mathbf{w}$ be a real square linear system with $\mathbb{H}(\Xi) \succ {O}$. Then, the residuals of the iterates generated by applying GMRES to solving $\Xi \mathbf{q} = \mathbf{w}$ satisfy
    \begin{equation*}
        \|  \mathbf{r_k} \|_{2} \leq \left( 1 - \frac{\lambda_{\textrm{min}}(\mathbb{H}(\Xi))^{2}}{\|\Xi\|_{2}^{2}} \right)^{k/2}  \|  \mathbf{r_0} \|_{2},
    \end{equation*}
    where $\mathbf{r_k}=\mathbf{w}-\Xi\mathbf{q_k}$ with $\mathbf{q_k}~(k\geq 1)$ being the $k$-th GMRES iterate and $\mathbf{q_0}$ being an arbitrary initial guess.
\end{lemma}

% lemma: GMRES conv scaled system
\begin{lemma}\label{lm:gmres_conv}
    Given $\delta \in (0,1)$, for any $\epsilon \in (0, c_{\tau}]$, where $c_{\tau} := \frac{\delta\sqrt{\tau}}{\delta\sqrt{\tau}+2  \sqrt{T}}$, the residuals of the iterates generated by applying GMRES to solving the auxiliary linear system \eqref{auxiliarysystem} satisfy
    \begin{equation*}
        \|  \tilde{\mathbf{r}}_k \|_{2} \leq \left( \frac{\sqrt{-\delta^2+8\delta+2}}{2+\delta} \right)^{k}  \|  \tilde{\mathbf{r}}_0 \|_{2},
    \end{equation*}
    where $\tilde{\mathbf{r}}_k =\tilde{\mathbf{b}}-\widetilde{\mathcal{B}}\widetilde{\mathcal{H}}_{\epsilon}^{-1}\tilde{\mathbf{x}}_k$ with $\tilde{\mathbf{x}}_k~(k\geq 1)$ being the $k$-th GMRES iterate and $\tilde{\mathbf{x}}_0$ being an arbitrary initial guess.
\end{lemma}
\begin{proof}
    By Lemma \ref{lem:2_norm_B_sym_H_eps_inv_minus_I}, we have
    \begin{eqnarray*}
        \| \mathbb{H}(\widetilde{\mathcal{B}}\widetilde{\mathcal{H}}_{\epsilon}^{-1}-I_{2mn}) \|_{2} &\leq& \frac{2   \epsilon\sqrt{n}}{1-c_{\tau}} \\
        &=& \frac{\epsilon\delta}{c_{\tau}}\\
        &\leq& \delta.
    \end{eqnarray*}
    Then,
    \begin{eqnarray}\label{eqn:P_eps_inv_A_pos}
       \mathbb{H}(\widetilde{\mathcal{B}}\widetilde{\mathcal{H}}_{\epsilon}^{-1}) &=& I_{2mn} + \mathbb{H}(\widetilde{\mathcal{B}}\widetilde{\mathcal{H}}_{\epsilon}^{-1}-I_{2mn})\\\nonumber
        &\succeq& (1-\delta) I_{2mn} \\\nonumber
        &\succ& {O}.
    \end{eqnarray}
    Since $  \mathbb{H}(\widetilde{\mathcal{B}}\widetilde{\mathcal{H}}_{\epsilon}^{-1})\succ {O}$, Lemma \ref{lem:gmres_conv_original} is applicable to the preconditioned system \eqref{auxiliarysystem}. From (\ref{eqn:P_eps_inv_A_pos}), it is clear that
    \begin{eqnarray*}
        \lambda_{\textrm{min}}\left( \mathbb{H}\left(\widetilde{\mathcal{B}}\widetilde{\mathcal{H}}_{\epsilon}^{-1}\right)\right)^{2} \geq (1-\delta)^{2}.
    \end{eqnarray*}
    
    By Lemma \ref{lem:2_norm_B_H_eps_inv}, we have
    \begin{eqnarray*}
        \| \widetilde{\mathcal{B}}\widetilde{\mathcal{H}}_{\epsilon}^{-1}\|_{2} &\leq& \sqrt{2} \left(1 + \frac{  \epsilon \sqrt{n}}{1-c_{\tau}}\right)\\
        &\leq& \sqrt{2} \left( 1+\frac{\delta}{2} \right).
    \end{eqnarray*}

    Then, Lemma \ref{lem:gmres_conv_original} gives
    \begin{eqnarray*}
         \|  \tilde{\mathbf{r}}_k\|_{2} 
         &\leq&
         \left( 1 - \frac{(1-\delta)^2}{\left(\sqrt{2} \left( 1+\frac{\delta}{2} \right)\right)^2} \right)^{k/2}  \|  \tilde{\mathbf{r}}_0 \|_{2}\\
         &\leq&
         \left( \frac{\sqrt{-\delta^2+8\delta+2}}{2+\delta} \right)^{k}  \|  \tilde{\mathbf{r}}_0\|_{2}.
    \end{eqnarray*}
    The proof is complete.
\end{proof}

% theorem: GMRES conv full system
\begin{theorem}\label{thm:gmres_conv}
     Given $\delta \in (0,1)$, for any $\epsilon \in (0, c_{\tau}]$, where $c_{\tau} := \frac{\delta\sqrt{\tau}}{\delta\sqrt{\tau}+2  \sqrt{T}}$, the residuals of the iterates generated by applying GMRES to solving the preconditioned linear system \eqref{eqn:preconditioned_system} satisfy
    \begin{equation*}
        \| \mathbf{r}_k \|_{2} \leq \sqrt{c_0}\left( \frac{\sqrt{-\delta^2+8\delta+2}}{2+\delta} \right)^{k}  \|  \mathbf{r}_0 \|_{2},
    \end{equation*}
    where $c_0$ defined in \eqref{eqn:constant_c0} is a positive constant independent of the matrix size, $\mathbf{r}_k =\mathbf{b}-\mathcal{A}\mathcal{P}_{\epsilon}^{-1}\mathbf{x}_k~(k\geq 0)$ with $\mathbf{x}_k~(k\geq 1)$ being the $k$-th GMRES iterate and $\mathbf{x}_0$ being an arbitrary initial guess.
\end{theorem}
\begin{proof}
    Let $\tilde{\mathbf{x}}_0=\mathcal{W}^{-\frac{1}{2}}\mathcal{G}^{-1}\mathbf{x}_0$. Then, it holds that $\mathbf{x}_0=\mathcal{G}\mathcal{W}^{\frac{1}{2}}\tilde{\mathbf{x}}_0$. Take $\tilde{\mathbf{x}}_0$ as an initial guess of GMRES solver for solving the auxiliary linear system \eqref{auxiliarysystem}. Then, according to Theorem \ref{gmrescvgrelationthm}, we see that
    \begin{equation*}
        \left\|\mathbf{r}_{k}\right\|_{2} \leq \frac{1}{\sqrt{2}}||\mathcal{W}^{\frac{1}{2}}||_2||\tilde{\bf r}_k||_2,\quad k=1,2,...,
    \end{equation*}
    where $\tilde{\mathbf{r}}_{k}:=\tilde{\bf b} - \widetilde{\mathcal{B}}\widetilde{\mathcal{H}}_{\epsilon}^{-1} \tilde{\mathbf{x}}_{k}$ denotes the residual vector at the $k$-th GMRES iteration for solving \eqref{auxiliarysystem} and $\tilde{\mathbf{x}}_{k}$ denotes the $k$-th iterate of GMRES solver for solving \eqref{auxiliarysystem}. According to Lemma \ref{lm:gmres_conv}, we can further estimate $||\tilde{\bf r}_k||_2$ as 
     \begin{equation*}
        \|  \tilde{\mathbf{r}}_k \|_{2} \leq \left( \frac{\sqrt{-\delta^2+8\delta+2}}{2+\delta} \right)^{k}  \|  \tilde{\mathbf{r}}_0 \|_{2},
    \end{equation*}
    where $\tilde{\mathbf{r}}_{0}:=\tilde{\bf b} - \widetilde{\mathcal{B}}\widetilde{\mathcal{H}}_{\epsilon}^{-1} \tilde{\mathbf{x}}_{0}$ denotes the initial residual vector. Therefore,
    \begin{equation*}
       \left\|\mathbf{r}_{k}\right\|_{2} \leq \frac{1}{\sqrt{2}}||\mathcal{W}^{\frac{1}{2}}||_2\left( \frac{\sqrt{-\delta^2+8\delta+2}}{2+\delta} \right)^{k}  \|  \tilde{\mathbf{r}}_0 \|_{2},\quad k=1,2,\dots. 
    \end{equation*}
Note that $\tilde{\mathbf{r}}_0=\mathcal{W}^{-\frac{1}{2}}\mathcal{G}^{-1}\mathbf{r}_0$. Therefore,
\begin{align*}
    \left\|\mathbf{r}_{k}\right\|_{2}& \leq \frac{1}{\sqrt{2}}||\mathcal{W}^{\frac{1}{2}}||_2\left( \frac{\sqrt{-\delta^2+8\delta+2}}{2+\delta} \right)^{k}  \|  \mathcal{W}^{-\frac{1}{2}}\mathcal{G}^{-1}\mathbf{r}_0 \|_{2}\\
    &\leq  \frac{1}{\sqrt{2}}||\mathcal{W}^{\frac{1}{2}}||_2\left( \frac{\sqrt{-\delta^2+8\delta+2}}{2+\delta} \right)^{k} \|  \mathcal{W}^{-\frac{1}{2}} \|_{2} \|  \mathcal{G}^{-1}\|_{2} \|  \mathbf{r}_0 \|_{2}\\
    &=  \frac{1}{\sqrt{2}}||\mathcal{W}^{\frac{1}{2}}||_2\left( \frac{\sqrt{-\delta^2+8\delta+2}}{2+\delta} \right)^{k} \|  \mathcal{W}^{-\frac{1}{2}} \|_{2} \sqrt{2} \|  \mathbf{r}_0 \|_{2}\\
    &=\kappa_2(\mathcal{W}^{\frac{1}{2}})\left( \frac{\sqrt{-\delta^2+8\delta+2}}{2+\delta} \right)^{k}\|  \mathbf{r}_0 \|_{2}\\
    &=\sqrt{\kappa_2(M_m)}\left( \frac{\sqrt{-\delta^2+8\delta+2}}{2+\delta} \right)^{k}\|  \mathbf{r}_0 \|_{2}\\
    &\leq \sqrt{c_0}\left( \frac{\sqrt{-\delta^2+8\delta+2}}{2+\delta} \right)^{k}\|  \mathbf{r}_0 \|_{2},\quad k=1,2,\dots .
\end{align*}
The proof is complete.
\end{proof}

As a consequence of Theorem \ref{thm:gmres_conv}, GMRES with the proposed preconditioner can achieve a mesh-independent convergence rate when $\epsilon = \mathcal{O}(\sqrt{\tau})$.

\section{Implementation}\label{sec:implementation}

First, we discuss the computation of $\mathcal{A}\mathbf{v}$ for a given vector $\mathbf{v}$. The matrix-vector product $\mathcal{A}\mathbf{v}$ can be computed in $\mathcal{O}(mn)$ since $\mathcal{A}$ is a sparse matrix consisting of two simple bidiagonal block Toeplitz matrices. The required storage is $\mathcal{O}(mn)$. 

At each GMRES iteration, the matrix-vector product $\mathcal{P}_{\epsilon}^{-1}\mathbf{v}$ for a given vector $\mathbf{v}$ needs to be computed. Recalling that $\epsilon$-circulant matrices are diagonalizable via a similarity transformation involving a diagonal matrix and a discrete Fourier matrix $\mathbb{F}_{n} =\frac{1}{\sqrt{n}}[\theta_{n}^{(i-1)(j-1)}]_{i,j=1}^{n}\in \mathbb{C}^{n\times n}$ with $\theta_{n} = \exp{(\frac{2\pi \mathbf{i}}{n})}$, we can represent the matrix $C_{\epsilon,n}^{(j)}$ defined by \eqref{eqn:matrix_C_eps_n} using the diagonalization $C_{\epsilon,n}^{(j)}=D_{\epsilon}^{-1} \mathbb{F}_{n} \Lambda_{\epsilon,n}^{(j)} \mathbb{F}_{n}^{*} D_{\epsilon}$. Note that $\Lambda_{\epsilon,n}^{(j)}$ is a diagonal matrix, for $j=1,2$.

Hence, we can decompose $\mathcal{P}_{\epsilon}$ from (\ref{eqn:matrix_P_eps}) as follows:
\begin{eqnarray*}
    &&\mathcal{P}_{\epsilon}\\
    &=& \frac{1}{2}\begin{bmatrix} 
        I_{mn}  &  I_{mn} \\
        -I_{mn}  &  I_{mn} 
    \end{bmatrix}
    \\
    &&\times
    \begin{bmatrix} 
        (C_{\epsilon,n}^{(1)} + \alpha C_{\epsilon,n}^{(2)})\otimes M_{m}+ \tau C_{\epsilon,n}^{(2)} \otimes K_m  & \\
        & (C_{\epsilon,n}^{(1)} + \alpha C_{\epsilon,n}^{(2)})^{\top}\otimes M_{m}+ \tau (C_{\epsilon,n}^{(2)})^{\top} \otimes K_m 
    \end{bmatrix}\\
    &=& \frac{1}{2}\begin{bmatrix} 
        I_{mn}  &  I_{mn} \\
        -I_{mn}  &  I_{mn} 
    \end{bmatrix}
    \\
    &&\times
    \mathcal{U}
    \begin{bmatrix} 
         (\Lambda^{(1)}_{\epsilon,n} + \alpha \Lambda^{(2)}_{\epsilon,n})   \otimes M_{m} + \tau \Lambda^{(2)}_{\epsilon,n} \otimes K_{m} & \\
        & (\Lambda^{(1)}_{\epsilon,n} + \alpha \Lambda^{(2)}_{\epsilon,n})^{*}   \otimes M_{m} + \tau (\Lambda^{(2)}_{\epsilon,n})^{*} \otimes K_{m}
    \end{bmatrix}
    \mathcal{U}^{-1}.
\end{eqnarray*}
Here, $\mathcal{U}=\begin{bmatrix} 
D_{\epsilon}^{-1} \mathbb{F}_{n} \otimes I_{m} & \\
 & D_{\epsilon}\mathbb{F}_{n} \otimes I_{m}
\end{bmatrix}$, $D_{\epsilon}=\operatorname{diag} (\epsilon^{\frac{i-1}{n}})_{i=1}^{n}$. Moreover, $\Lambda_{\epsilon,n}^{(j)}= \operatorname{diag}(\lambda_{\epsilon,i-1}^{(j)})_{i=1}^{n},~ j=1,2,$ where $\lambda_{\epsilon,k}^{(1)}=1-\epsilon^{\frac{1}{n}} \theta_{n}^{-k}$, $\lambda_{\epsilon,k}^{(2)}=\frac{1}{2}+\frac{1}{2}\epsilon^{\frac{1}{n}} \theta_{n}^{-k}$.

Therefore, the computation of $\mathbf{w} = \mathcal{P}_{\epsilon}^{-1}\mathbf{v}$ can be implemented by the following four steps. 

\begin{enumerate}[1.]
    \item $\textrm{Compute}~\widehat{\mathbf{v}} = \left( \frac{1}{2}
    \begin{bmatrix} 
        I_{mn}  &  I_{mn} \\
        -I_{mn}  &  I_{mn} 
    \end{bmatrix} \right)^{-1} \mathbf{v} = \begin{bmatrix} 
     I_{mn}  &  -I_{mn} \\
     I_{mn}  &  I_{mn} 
    \end{bmatrix} \mathbf{v}$.
    
    \item $\textrm{Compute}~\widetilde{\mathbf{v}} = \mathcal{U}^{-1}\widehat{\mathbf{v}}$,

    \item Compute $\widetilde{\mathbf{w}} = \begin{bmatrix} Z_1 & 0 \\ 0 & Z_2 \end{bmatrix}^{-1} \widetilde{\mathbf{v}}$, where:
    \begin{align*}
        Z_1 &= (\Lambda^{(1)}_{\epsilon,n} + \alpha \Lambda^{(2)}_{\epsilon,n}) \otimes M_{m} + \tau \Lambda^{(2)}_{\epsilon,n} \otimes K_{m}, \\
        Z_2 &= (\Lambda^{(1)}_{\epsilon,n} + \alpha \Lambda^{(2)}_{\epsilon,n})^{*} \otimes M_{m} + \tau (\Lambda^{(2)}_{\epsilon,n})^{*} \otimes K_{m}.
    \end{align*}
    
    \item $\textrm{Compute}~\mathbf{w} = \mathcal{U}\widetilde{\mathbf{w}}$.
\end{enumerate}

The matrix-vector multiplication in Step 1 requires only $\mathcal{O}(mn)$ operations. Steps 2 and 4 can both be performed using FFTs, each with a computational cost of $\mathcal{O}(mn\log n)$. 

In Step 3, the resulting shifted Laplacian systems can be solved independently, for example, using a standard multigrid method. More precisely, the complex-shifted Laplacian system can be rewritten as
\begin{equation}\label{eqn:complex_shifted_L_eqn}
    \begin{bmatrix} 
        W_1 & 0 \\ 
        0 & W_2 
    \end{bmatrix} \widehat{\mathbf{w}} = \widetilde{\widetilde{\mathbf{v}}},
\end{equation}
where
\begin{align*}
    W_1 &= (\Lambda_{\epsilon,n} + \alpha I_{n}) \otimes I_{m} + \tau I_{n} \otimes M_{m}^{-\frac{1}{2}}K_{m}M_{m}^{-\frac{1}{2}}, \\
    W_2 &= (\Lambda_{\epsilon,n} + \alpha I_{n})^{*} \otimes I_{m} + \tau I_{n} \otimes M_{m}^{-\frac{1}{2}}K_{m}M_{m}^{-\frac{1}{2}},
\end{align*}
$\widehat{\mathbf{w}} = \begin{bmatrix}
    \Lambda^{(2)}_{\epsilon,n}\otimes M_{m}^{\frac{1}{2}}&\\ &(\Lambda^{(2)}_{\epsilon,n})^{*}\otimes M_{m}^{\frac{1}{2}}
\end{bmatrix}\widetilde{\mathbf{w}}$, $ \widetilde{\widetilde{\mathbf{v}}}=\begin{bmatrix}
    I_{n}\otimes M_{m}^{-\frac{1}{2}}& \\&I_{n}\otimes M_{m}^{-\frac{1}{2}}
\end{bmatrix}\widetilde{\mathbf{v}}$, and $\Lambda_{\epsilon,n} = \Lambda^{(1)}_{\epsilon,n}(\Lambda^{(2)}_{\epsilon,n})^{-1}$. Since $\epsilon\in(0,1)$, $\lambda_{\epsilon,k}^{(2)}\neq0$ for all
$k=0,\ldots,n-1$, and hence $\Lambda_{\epsilon,n}^{(2)}$ is invertible.

The following simple lemma shows that the eigenvalues of $\Lambda_{\epsilon,n}$ have positive real parts.
\begin{lemma}\label{lem:eigenvalues_imp}
    Let $\epsilon \in (0,1)$, $n\in \mathbb{N}$, and $k\in\{0,1,\dots,n-1\}$. Then, 
    \begin{equation*}
        \Re\left(\frac{\lambda_{\epsilon,k}^{(1)}}{\lambda_{\epsilon,k}^{(2)}}\right) = \Re \left(\frac{2(1 - \epsilon^{\frac{1}{n}} \theta_{n}^{-k})}{1 + \epsilon^{\frac{1}{n}} \theta_{n}^{-k}} \right) >0,
    \end{equation*}
    where $\theta_{n} = \exp\left(\frac{2\pi \mathbf{i}}{n}\right)$.
\end{lemma}
\begin{proof}
    Denote $z=\epsilon^{\frac{1}{n}}\theta_{n}^{-k} = \epsilon^{\frac{1}{n}}\exp\left(\frac{-2\pi \mathbf{i} k}{n}\right)$, then we get
    \begin{align*}
        \frac{\lambda_{\epsilon,k}^{(1)}}{\lambda_{\epsilon,k}^{(2)}} = \frac{2(1-z)}{1+z} = \frac{2(1-z)(1+\overline{z})}{|1+z|^2}.
    \end{align*}
    Note that $\Re((1-z)(1+\overline{z})) = 1-|z|^2 = 1-\epsilon^{\frac{2}{n}}>0$, and $|1+z|^2 > 0$. Therefore,
    \begin{align*}
        \Re\left(\frac{\lambda_{\epsilon,k}^{(1)}}{\lambda_{\epsilon,k}^{(2)}}\right) =  \frac{2(1-\epsilon^{\frac{2}{n}})}{|1+z|^2}  > 0.
    \end{align*}
    The proof is complete.
\end{proof}

Following the discussion in \cite{HeLiu2022}, we consider the linear system associated with the first block for $l=1,2,\ldots,n$:
\begin{equation}\label{eqn:small_complex_shifted_eqn}
\left((\lambda_{\epsilon,l-1}+\alpha)I_{m}+\tau M_{m}^{-\frac{1}{2}}K_{m}M_{m}^{-\frac{1}{2}}\right)\widehat{\mathbf{w}}_{l} = \widetilde{\widetilde{\mathbf{v}}}_{l},
\end{equation}
where $
    \lambda_{\epsilon,k}
    =
    \frac{\lambda_{\epsilon,k}^{(1)}}
         {\lambda_{\epsilon,k}^{(2)}},
    ~ k=0,1,\ldots,n-1$. A similar linear system arises from the second block of \eqref{eqn:complex_shifted_L_eqn}.

By Lemma~\ref{lem:eigenvalues_imp}, the eigenvalues
$\lambda_{\epsilon,l-1}$ have positive real parts. Since
$M_m^{-\frac{1}{2}}K_mM_m^{-\frac{1}{2}}$ is symmetric positive definite, its eigenvalues are positive. Therefore, the eigenvalues of
$    (\lambda_{\epsilon,l-1}+\alpha)I_m
    +\tau M_m^{-\frac{1}{2}}K_mM_m^{-\frac{1}{2}}$
also have positive real parts. This property, together with the structure of the shifted system, is favorable for the application of multigrid methods. In particular, the term
$(\lambda_{\epsilon,l-1}+\alpha)I_m$ is a scalar shift and therefore does not alter the eigenvectors of
$M_m^{-\frac{1}{2}}K_mM_m^{-\frac{1}{2}}$. Hence, the distinction between smooth and oscillatory spatial error components associated with the underlying spatial operator is preserved.

Multigrid methods for complex-shifted systems have been studied in
\cite{HockingGreif2021,HeLiu2022}. In particular, local Fourier analysis is used in \cite{HockingGreif2021} to investigate the smoothing properties of relaxation schemes for complex-shifted systems and to derive suitable relaxation parameters for effectively damping high-frequency error components. The remaining smooth error components can then be treated using coarse-grid correction. These observations indicate that multigrid methods equipped with an appropriate relaxation scheme are suitable for the complex-shifted systems in
\eqref{eqn:small_complex_shifted_eqn}, making multigrid a practical choice for approximately solving the systems arising from
\eqref{eqn:complex_shifted_L_eqn}.

For the above-mentioned implementation, it is worth noting that a mixed-precision strategy for the block $\epsilon$-circulant preconditioner on modern CPU--GPU architectures has recently been proposed in \cite{2025JSIAM}. However, high-performance computing implementations, including this and other related approaches, are beyond the scope of this work and are therefore not considered in our numerical experiments.

\section{Numerical Result}\label{sec:numerical}
In this section, we provide several numerical results to show the performance of our proposed preconditioners. All numerical experiments are carried out using MATLAB 2025a on a PC with AMD Ryzen 7 9700X  CPU 3.80GHz and 32 GB RAM. 

The CPU time in seconds is measured using MATLAB built-in functions $\texttt{tic}$ and $\texttt{toc}$. Steps $2$ and $4$ in Section \ref{sec:implementation} are implemented by the function $\texttt{fft}$ as the discrete sine transform and fast Fourier transform, respectively. We used the \texttt{gmres\_r} function, which is implemented in the IFISS package \cite{ifiss}, for right-preconditioned GMRES without restart. We chose a zero initial guess and a stopping tolerance of $10^{-8}$ based on the reduction in relative residual norms for all Krylov subspace solvers tested unless otherwise indicated.

In the related tables, we denote by `Iter' the number of iterations for solving a linear system by an iterative solver within the given accuracy. Denote by `DoF' the number of unknowns in a linear system. Also, GMRES-$\mathcal{P}_{\epsilon}$ denotes GMRES with the preconditioner $\mathcal{P}_{\epsilon}$.

The time interval $[0,T]$ and the spatial domain $\Omega$ are partitioned
uniformly with time step $\tau=\frac{T}{n}$ and spatial mesh width $h,$
respectively. In the two-dimensional experiments, each spatial coordinate is discretized using mesh width $h = \frac{1}{N_x + 1}$, yielding $m = N_x^2$ interior spatial unknowns. We choose $n = h^{-1}$ time intervals, so that $\tau = \frac{T}{n} = Th$. Consequently, the all-at-once system has $2mn$ degrees of freedom. The values of $h$ used in the experiments are reported in the corresponding tables. We note that the finite difference
method is employed throughout all numerical experiments.

We define the error measure $e_h$ by
\begin{align*}\label{eqn:error_measure}
e_h
&:=
\max\left\{
\|\mathbf{y}-y\|_{L^\infty_\tau(L^2(\Omega))},
\|\mathbf{p}-p\|_{L^\infty_\tau(L^2(\Omega))}
\right\} \notag\\
&=
h^{d/2}
\max\left\{
\max_{1\leq j\leq n}
\left\|\mathbf{y}_m^{(j)}-y(\Omega_h,j)\right\|_2,\,
\max_{0\leq j\leq n-1}
\left\|\mathbf{p}_m^{(j)}-p(\Omega_h,j)\right\|_2
\right\}.
\end{align*}
Here, $\mathbf{y}_m^{(j)}$ and $\mathbf{p}_m^{(j)}$ are the numerical
approximations to $y$ and $p$, respectively, at the $j$-th time step,
while $y(\Omega_h,j)$ and $p(\Omega_h,j)$ denote the values of the
corresponding exact solutions on the spatial grid $\Omega_h$ at
the $j$-th time step.

For all reported experiments, we set $\epsilon=\min\{\frac{1}{2},\frac{1}{2} \tau \}$ for GMRES-$\mathcal{P}_{\epsilon}$. Thus, $\epsilon=\mathcal{O}(\tau)$. This choice is asymptotically more restrictive than the sufficient condition in Theorem~\ref{thm:gmres_conv}.

\begin{example}\label{ex:example1}
{\rm
    We consider the following two-dimensional problem of solving (\ref{eqn:Cost_functional_heat}), where $\Omega=(0,1)^2$, $T = 1$, $a(x_1,x_2)=1$, and
    \begin{align*}
        f(x_1,x_2,t)&=(2\pi^2 -1)e^{-t}\sin{(\pi x_1)}\sin{(\pi x_2)},\\
        g(x_1,x_2,t)&=e^{-t}\sin{(\pi x_1)}\sin{(\pi x_2)},
    \end{align*}
    The exact solution is given by
    \begin{eqnarray*}
        y(x_1,x_2,t)=e^{-t}\sin{(\pi x_1)}\sin{(\pi x_2)},\quad p=0.
    \end{eqnarray*}

In this example, $K_m$ is diagonalized by the two-dimensional discrete sine transform, equivalently by a Kronecker product of one-dimensional sine-transform matrices. We therefore apply the discrete sine transforms using the MATLAB's \texttt{dst} function to solve the shifted Laplacian linear system in Step $3$ of the four-step procedure in Section \ref{sec:implementation}.

Table \ref{tab:table1} reports the iteration counts, CPU times, and errors of GMRES-$\mathcal{P_\epsilon}$ for various values of $\gamma$ using the Crank--Nicolson method. The results lead to the following observations: (i) the iteration counts remain nearly independent of mesh refinement, while the CPU times increase with the problem dimension; and (ii) the errors in most cases decrease as the mesh is refined.

% \usepackage{booktabs}
% \usepackage{multirow}
\begin{table}[]
\caption{Results of GMRES-$\mathcal{P}_{\epsilon}$ for Example \ref{ex:example1} }
\label{tab:table1}
\centering
\begin{tabular}{@{}clclccccc@{}}
\toprule
\multicolumn{2}{c}{\multirow{2}{*}{$\gamma$}} & \multicolumn{2}{c}{\multirow{2}{*}{$h$}} & \multirow{2}{*}{DoF} & \multirow{2}{*}{$\epsilon$} & \multicolumn{3}{c}{GMRES-$\mathcal{P}_{\epsilon}$} \\ \cmidrule(l){7-9} 
\multicolumn{2}{c}{} & \multicolumn{2}{c}{} &  &  & Iter & CPU & $e_{h}$ \\ \midrule
\multicolumn{2}{c}{\multirow{4}{*}{$10^{-10}$}} & \multicolumn{2}{c}{$2^{-5}$} & 61504 & 1.56E-02 & 4 & 0.031 & 1.68E-09 \\
\multicolumn{2}{c}{} & \multicolumn{2}{c}{$2^{-6}$} & 508032 & 7.81E-03 & 4 & 0.253 & 2.30E-08 \\
\multicolumn{2}{c}{} & \multicolumn{2}{c}{$2^{-7}$} & 4129024 & 3.91E-03 & 6 & 2.997 & 1.04E-09 \\
\multicolumn{2}{c}{} & \multicolumn{2}{c}{$2^{-8}$} & 33292800 & 1.95E-03 & 6 & 24.442 & 5.98E-10 \\ \midrule
\multicolumn{2}{c}{\multirow{4}{*}{$10^{-8}$}} & \multicolumn{2}{c}{$2^{-5}$} & 61504 & 1.56E-02 & 6 & 0.025 & 1.12E-07 \\
\multicolumn{2}{c}{} & \multicolumn{2}{c}{$2^{-6}$} & 508032 & 7.81E-03 & 6 & 0.358 & 6.71E-08 \\
\multicolumn{2}{c}{} & \multicolumn{2}{c}{$2^{-7}$} & 4129024 & 3.91E-03 & 6 & 2.999 & 1.08E-07 \\
\multicolumn{2}{c}{} & \multicolumn{2}{c}{$2^{-8}$} & 33292800 & 1.95E-03 & 5 & 19.360 & 4.37E-09 \\ \midrule
\multicolumn{2}{c}{\multirow{4}{*}{$10^{-6}$}} & \multicolumn{2}{c}{$2^{-5}$} & 61504 & 1.56E-02 & 8 & 0.051 & 2.90E-06 \\
\multicolumn{2}{c}{} & \multicolumn{2}{c}{$2^{-6}$} & 508032 & 7.81E-03 & 9 & 0.504 & 7.26E-07 \\
\multicolumn{2}{c}{} & \multicolumn{2}{c}{$2^{-7}$} & 4129024 & 3.91E-03 & 9 & 4.456 & 1.81E-07 \\
\multicolumn{2}{c}{} & \multicolumn{2}{c}{$2^{-8}$} & 33292800 & 1.95E-03 & 9 & 34.536 & 4.54E-08 \\ \midrule
\multicolumn{2}{c}{\multirow{4}{*}{$10^{-4}$}} & \multicolumn{2}{c}{$2^{-5}$} & 61504 & 1.56E-02 & 15 & 0.061 & 2.87E-05 \\
\multicolumn{2}{c}{} & \multicolumn{2}{c}{$2^{-6}$} & 508032 & 7.81E-03 & 15 & 0.953 & 7.19E-06 \\
\multicolumn{2}{c}{} & \multicolumn{2}{c}{$2^{-7}$} & 4129024 & 3.91E-03 & 15 & 7.529 & 1.80E-06 \\
\multicolumn{2}{c}{} & \multicolumn{2}{c}{$2^{-8}$} & 33292800 & 1.95E-03 & 16 & 64.304 & 4.49E-07 \\ \midrule
\multicolumn{2}{c}{\multirow{4}{*}{$10^{-2}$}} & \multicolumn{2}{c}{$2^{-5}$} & 61504 & 1.56E-02 & 20 & 0.088 & 2.77E-04 \\
\multicolumn{2}{c}{} & \multicolumn{2}{c}{$2^{-6}$} & 508032 & 7.81E-03 & 20 & 1.339 & 6.91E-05 \\
\multicolumn{2}{c}{} & \multicolumn{2}{c}{$2^{-7}$} & 4129024 & 3.91E-03 & 20 & 10.442 & 1.73E-05 \\
\multicolumn{2}{c}{} & \multicolumn{2}{c}{$2^{-8}$} & 33292800 & 1.95E-03 & 20 & 82.332 & 4.31E-06 \\ \midrule
\multicolumn{2}{c}{\multirow{4}{*}{$1$}} & \multicolumn{2}{c}{$2^{-5}$} & 61504 & 1.56E-02 & 10 & 0.040 & 3.42E-04 \\
\multicolumn{2}{c}{} & \multicolumn{2}{c}{$2^{-6}$} & 508032 & 7.81E-03 & 10 & 0.653 & 8.51E-05 \\
\multicolumn{2}{c}{} & \multicolumn{2}{c}{$2^{-7}$} & 4129024 & 3.91E-03 & 10 & 4.874 & 2.13E-05 \\
\multicolumn{2}{c}{} & \multicolumn{2}{c}{$2^{-8}$} & 33292800 & 1.95E-03 & 10 & 38.827 & 5.31E-06 \\ \bottomrule
\end{tabular}
\end{table}
}
\end{example}

\begin{example}\label{ex:example2}
    We consider the following two-dimensional problem of solving (\ref{eqn:Cost_functional_heat}) with a variable diffusion coefficient $a(x_1,x_2)$, where $\Omega=(0,1)^2$, $T=1$, $a(x_1,x_2)=10^{-5} \sin{(\pi x_1 x_2)}$, and
    \begin{multline*}
        f(x_1,x_2,t)= - \sin{(\pi t)}\sin{(\pi x_1)}\sin{(\pi x_2)} + e^{-t} x_1 (1-x_1) [2\times 10^{-5}\sin{(\pi x_1 x_2)}\\
        - x_2 (1-x_2) - 10^{-5} \pi \cos{(\pi x_1 x_2)} x_1 (1-2x_2)]\\
        +e^{-t} x_2 (1-x_2) [2\times 10^{-5} \sin{(\pi x_1 x_2)} - 10^{-5} \pi \cos{(\pi x_1 x_2)} x_2 (1-2x_1)],
    \end{multline*}
    \begin{multline*}
        g(x_1,x_2,t)=-\gamma \pi \cos{(\pi t)}\sin{(\pi x_1)}\sin{(\pi x_2)} + e^{-t} x_1 (1-x_1) x_2 (1-x_2)\\
        - 10^{-5}\gamma \pi^2 \sin{(\pi t)}[-2\sin{(\pi x_1 x_2)}\sin{(\pi x_1)}\sin{(\pi x_2)} \\
        + \cos{(\pi x_1 x_2)}(x_1\sin{(\pi x_1)}\cos{(\pi x_2)}+x_2\cos{(\pi x_1)}\sin{(\pi x_2)})].
    \end{multline*}
    The exact solution is given by
    \begin{eqnarray*}
        y(x_1,x_2,t)=e^{-t} x_1 (1-x_1) x_2 (1-x_2),\quad p(x_1,x_2,t)=\gamma\sin{(\pi t)}\sin{(\pi x_1)}\sin{(\pi x_2)}.
    \end{eqnarray*}
\end{example}

Since $K_m$ is not fast diagonalizable in this example, we applied one iteration of the V-cycle geometric multigrid method to solve the shifted Laplacian linear system, as detailed in Section \ref{sec:implementation}. The Gauss-Seidel method is employed as the pre-smoother and no post-smoother is used in the multigrid method.

Table \ref{tab:table2} presents the iteration counts, CPU time, and errors for GMRES-$\mathcal{P}_{\epsilon}$ with the preconditioner for various values of $\gamma$ in the Crank--Nicolson method. Similar to the previous example, we observe that GMRES-$\mathcal{P}_{\epsilon}$ maintains almost constant iteration counts with respect to the mesh sizes across a broad range of $\gamma$ values, while the CPU times increase with the problem dimension and the errors decrease in most cases as the mesh is refined.

% \usepackage{booktabs}
% \usepackage{multirow}
\begin{table}[]
\caption{Results of GMRES-$\mathcal{P}_{\epsilon}$ for Example \ref{ex:example2} }
\label{tab:table2}
\centering
\begin{tabular}{@{}clclccccc@{}}
\toprule
\multicolumn{2}{c}{\multirow{2}{*}{$\gamma$}} & \multicolumn{2}{c}{\multirow{2}{*}{$h$}} & \multirow{2}{*}{DoF} & \multirow{2}{*}{$\epsilon$} & \multicolumn{3}{c}{GMRES-$\mathcal{P}_{\epsilon}$} \\ \cmidrule(l){7-9} 
\multicolumn{2}{c}{} & \multicolumn{2}{c}{} &  &  & Iter & CPU & $e_{h}$ \\ \midrule
\multicolumn{2}{c}{\multirow{4}{*}{$10^{-10}$}} & \multicolumn{2}{c}{$2^{-5}$} & 61504 & 1.56E-02 & 4 & 0.124 & 1.99E-12 \\
\multicolumn{2}{c}{} & \multicolumn{2}{c}{$2^{-6}$} & 508032 & 7.81E-03 & 4 & 0.667 & 9.60E-12 \\
\multicolumn{2}{c}{} & \multicolumn{2}{c}{$2^{-7}$} & 4129024 & 3.91E-03 & 4 & 5.329 & 3.50E-11 \\
\multicolumn{2}{c}{} & \multicolumn{2}{c}{$2^{-8}$} & 33292800 & 1.95E-03 & 4 & 40.884 & 6.08E-11 \\ \midrule
\multicolumn{2}{c}{\multirow{4}{*}{$10^{-8}$}} & \multicolumn{2}{c}{$2^{-5}$} & 61504 & 1.56E-02 & 4 & 0.097 & 2.21E-10 \\
\multicolumn{2}{c}{} & \multicolumn{2}{c}{$2^{-6}$} & 508032 & 7.81E-03 & 6 & 0.872 & 2.79E-11 \\
\multicolumn{2}{c}{} & \multicolumn{2}{c}{$2^{-7}$} & 4129024 & 3.91E-03 & 6 & 8.419 & 7.02E-12 \\
\multicolumn{2}{c}{} & \multicolumn{2}{c}{$2^{-8}$} & 33292800 & 1.95E-03 & 5 & 63.768 & 1.76E-12 \\ \midrule
\multicolumn{2}{c}{\multirow{4}{*}{$10^{-6}$}} & \multicolumn{2}{c}{$2^{-5}$} & 61504 & 1.56E-02 & 6 & 0.197 & 2.37E-09 \\
\multicolumn{2}{c}{} & \multicolumn{2}{c}{$2^{-6}$} & 508032 & 7.81E-03 & 5 & 0.910 & 5.65E-10 \\
\multicolumn{2}{c}{} & \multicolumn{2}{c}{$2^{-7}$} & 4129024 & 3.91E-03 & 5 & 8.454 & 1.41E-10 \\
\multicolumn{2}{c}{} & \multicolumn{2}{c}{$2^{-8}$} & 33292800 & 1.95E-03 & 5 & 67.462 & 3.53E-11 \\ \midrule
\multicolumn{2}{c}{\multirow{4}{*}{$10^{-4}$}} & \multicolumn{2}{c}{$2^{-5}$} & 61504 & 1.56E-02 & 5 & 0.169 & 1.53E-07 \\
\multicolumn{2}{c}{} & \multicolumn{2}{c}{$2^{-6}$} & 508032 & 7.81E-03 & 5 & 0.947 & 3.40E-08 \\
\multicolumn{2}{c}{} & \multicolumn{2}{c}{$2^{-7}$} & 4129024 & 3.91E-03 & 5 & 9.211 & 8.51E-09 \\
\multicolumn{2}{c}{} & \multicolumn{2}{c}{$2^{-8}$} & 33292800 & 1.95E-03 & 5 & 72.955 & 2.13E-09 \\ \midrule
\multicolumn{2}{c}{\multirow{4}{*}{$10^{-2}$}} & \multicolumn{2}{c}{$2^{-5}$} & 61504 & 1.56E-02 & 6 & 0.239 & 1.16E-05 \\
\multicolumn{2}{c}{} & \multicolumn{2}{c}{$2^{-6}$} & 508032 & 7.81E-03 & 6 & 1.142 & 2.90E-06 \\
\multicolumn{2}{c}{} & \multicolumn{2}{c}{$2^{-7}$} & 4129024 & 3.91E-03 & 8 & 14.835 & 7.25E-07 \\
\multicolumn{2}{c}{} & \multicolumn{2}{c}{$2^{-8}$} & 33292800 & 1.95E-03 & 8 & 117.694 & 1.81E-07 \\ \midrule
\multicolumn{2}{c}{\multirow{4}{*}{$1$}} & \multicolumn{2}{c}{$2^{-5}$} & 61504 & 1.56E-02 & 7 & 0.234 & 3.26E-04 \\
\multicolumn{2}{c}{} & \multicolumn{2}{c}{$2^{-6}$} & 508032 & 7.81E-03 & 7 & 1.331 & 8.15E-05 \\
\multicolumn{2}{c}{} & \multicolumn{2}{c}{$2^{-7}$} & 4129024 & 3.91E-03 & 7 & 12.910 & 2.04E-05 \\
\multicolumn{2}{c}{} & \multicolumn{2}{c}{$2^{-8}$} & 33292800 & 1.95E-03 & 8 & 116.320 & 5.09E-06 \\ \bottomrule
\end{tabular}
\end{table}

\section{Conclusions}\label{sec:conclusion}
In this work, we have developed a rotated block-diagonal $\epsilon$-circulant preconditioner for the second-order all-at-once linear systems arising from optimal control problems governed by parabolic equations. The proposed preconditioner improves the convergence of the GMRES method while achieving mesh-independent convergence when $\epsilon$ is appropriately chosen according to the theoretically derived estimate. Numerical experiments demonstrate the effectiveness and efficiency of the proposed preconditioning strategy. 

\section*{Acknowledgments}
The work of Sean Hon was supported in part by NSFC under grant 12401544.

%\bibliography{references}

\end{document}